\documentclass[pdflatex,sn-mathphys-num]{sn-jnl}

\usepackage{graphicx}%
\usepackage{multirow}%
\usepackage{amsmath,amssymb,amsfonts}%
\usepackage{amsthm}%
\usepackage{mathrsfs}%
\usepackage[title]{appendix}%
\usepackage{xcolor}%
\usepackage{textcomp}%
\usepackage{manyfoot}%
\usepackage{booktabs}%
\usepackage{algorithm}%
\usepackage{listings}%

\usepackage{algorithmic}
\usepackage{hyperref}
\usepackage{savesym}
\usepackage{mathtools}
\usepackage{booktabs}
\usepackage[normalem]{ulem}
\usepackage{tikz}

\usepackage{multirow}
\usepackage{framed} 
\usepackage{mathrsfs} 
\usepackage{euscript}

\def\R{\mathbb{R}}
\def\Rbnk{{\mathbb{R}^{n\times k}}}
\def\Rbkk{{\mathbb{R}^{k\times k}}}
\def\Rbnn{{\mathbb{R}^{n\times n}}}
\def\iSt{\mathrm{iSt}}

\def\SPD{\mathrm{SPD}}

\def\sym{\mathrm{sym}}
\def\jskew{	\mathcal{J}_{\mathrm{skew}}}

\def\e{\mathrm{e}}
\def\irm{\mathrm{i}}
\def\tr{\mathrm{tr}}
\def\diag{\mathrm{diag}}
\def\qr{\mathrm{qr}}

\def\R{\mathbb{R}}
\def\RX{\mathcal{R}}
\def\RZ{\mathcal{R}_X}
\def\RZi{\mathcal{R}_{X_{(j)}}}
\def\PX{\mathcal{P}_{X}}
\def\Df{\textsc{D}}
\def\d{\mathrm{d}}
\def\ddt{\frac{\d}{\d t}}
\def\T{\mathcal{T}} 

\def\grad{\mathrm{grad}f}

\def\gradm{\mathrm{grad}_{\mathbf{M}_{X}}}
\def\gM{\mathrm{g}_{\mathbf{M}_{X}}}
\def\Mx{\mathbf{M}_{X}}
\def\Mxa{\mathbf{M}_{X}^{-1}}

\def\symset{\mathrm{Sym}}

\newcommand\restr[2]{\ensuremath{\left.#1\right|_{#2}}}
\newcommand{\abs}[1]{\left|#1\right|}

\DeclareRobustCommand{\mlegend}[1]{%
	\tikz[baseline=-0.5ex]
	\draw[#1, line width=1pt]
	(0,0) -- (0.65,0);
}

\theoremstyle{thmstyleone}%
\newtheorem{theorem}{Theorem}
\newtheorem{proposition}[theorem]{Proposition}%

\theoremstyle{thmstyletwo}%
\newtheorem{remark}{Remark}%

\theoremstyle{thmstylethree}%

\begin{document}

\title[Indefinite QR based retraction and vector transports]{Indefinite QR factorization based retraction and application to first-order optimization methods on the indefinite Stiefel manifold}


\author[1]{\fnm{Dinh Van} \sur{Tiep}}\email{tiep.dv@tnut.edu.vn}

\author*[2]{\fnm{Nguyen Thanh} \sur{Son}}\email{ntson@tnus.edu.vn}


\affil[1]{\orgdiv{Faculty of Fundamental and Applied Sciences}, \orgname{Thai Nguyen University of Technology}, \orgaddress{\postcode{24131} \state{Thai Nguyen},  \country{Vietnam}}}

\affil*[2]{\orgdiv{Department of Mathematics and Informatics}, \orgname{Thai Nguyen University of Sciences}, \orgaddress{ \postcode{24118} \state{Thai Nguyen}, \country{Vietnam}}}


\abstract
{\unboldmath For a given $n\times n$ real, nonsingular, symmetric matrix $A$ and a $k\times k$ involutary matrix $J$, we consider factorization of a matrix $B = QR$, where $R$ is a $k\times k$ upper triangular matrix with positive diagonal entries and $Q\in \Rbnk$ satisfies  $Q^TAQ=J,$  We investigate the existence, uniqueness, and numerical procedures to compute the factorization. Moreover, viewed as a mapping, we also study the differentiation and its inverse. The obtained results serve our main goal--constructing new retraction and properly transporting tangent vectors for Riemannian optimization on the indefinite Stiefel manifold $\iSt_{A,J}(k,n)$. Numerical examples demonstrate that the proposed method outperforms existing approaches, particularly in terms of accuracy.}





\maketitle

\section{Introduction}\label{sec:Intro} Given nonsingular,  (possibly indefinite) symmetric matrices $A\in\Rbnn,J\in\Rbkk$ of which $J$ is involutary, i.e., $J^2=I_k$, the set 
\begin{equation}\label{eq:istkn}
	\iSt_{A,J}(k,n) = \left\{X\in\Rbnk: X^TAX = J\right\},
\end{equation}
was termed the indefinite Stiefel manifold once it is nonempty; see \cite[Lemma 2.1]{TiepSon2026}. 
As the name suggests, it is a proper extension of the widely known Stiefel and generalized Stiefel manifolds. Optimization of smooth functions whose variable lies in this manifold is an approach for solving various problems that can not be dealt with in the framework of (generalized) Stiefel manifold due to the indefiniteness. For instance, via trace minimization one can find some smallest generalized eigenpairs of symmetric positive-definite matrix pencils \cite{KovaV95}; it covers the linear response eigenvalue problem (LREVP) \cite{BaiL12,BaiL14}, the hyperbolic eigenvalue problem \cite{SlapT2000} as a special case which in turn provides a solution to hyperbolic PCA \cite{TabaKWM2024} and hyperbolic SVD \cite{OnnSB1989}.

The minimization problem
\begin{equation}\label{eq:optim_prob}
	\min_{X\in\Rbnk} f(X)\quad\mbox{subject to}\quad X\in \iSt_{A,J}(k,n),
\end{equation}
viewed as a constrained problem, can be approached via the popular augmented Lagrangian method (ALM) \cite{NoceW06,SunYuan2026}. Notably, exploiting the differentiable structure of the constraint set, Riemannian optimization methods \cite{AbsiMS08,Boumal23} have been proposed. Tiep and Son in \cite{TiepSon2026,TiepAOS2026} first formulated the geometry of the manifold associated with different metrics, then constructed two retraction mappings based on the Cayley transform and a quasi-geodesic path, and proposed globally convergent Riemannian gradient descent (RGD) schemes. Numerical examples there revealed that the ALM solution is usually less accurate as that of the Riemannian methods. Sato in \cite{Sato2026}, built the second-order geometry with respect to the generalized canonical metric \cite{TiepAOS2026} on $\iSt_{A,J}(k,n)$ and developed Riemannian trust-region and Newton's methods. Most recently, Peng and Gao \cite{PengGao2026} proposed a general quadratic manifold framework that allows a unified treatment of known Stiefel-type manifolds. Particularly, a retraction based on matrix polar factorization was also formulated.

The Cayley retraction and the one based on quasi-geodesic paths perform well in most cases but occasionally suffer from feasibility loss; see \cite[Tab. 4 and Tab. 6]{TiepSon2026}, \cite[Tab. 1]{TiepAOS2026}. This loss is light but it may lead to inaccuracy if the optimal solution is exploited further. Numerical examples in \cite{PengGao2026} showed, on fairly small-scale problems, that the polar decomposition based retraction helps slightly reduce the feasibility violation. In optimization on the Stiefel manifold, the classical QR matrix factorization offers a way to construct the QR retraction \cite[sect. 4.1]{AbsiMS08}. Since its main component is a Gram-Schmidt process, there is no surprise that it is the best candidate for conserving the feasibility. A similar situation is observed in optimization in the symplectic Stiefel manifold where the feasibility means the symplecticity of the matrix variable. SR matrix factorization \cite{DDora75} is investigated in \cite{GSS24} to develop a so-called SR retraction. Numerical examples there revealed that this retraction is always the best in maintaining the feasibility compared to the ones based on the symplectic Cayley transform \cite{GSAS21} and  quasi-geodesic curves \cite{GSAS21a}. The QR factorization is also a framework for a retraction on the generalized Stiefel manifold \cite{YgerBGR12,SatoA2019}.

To the best of our knowledge, there has been no such a retraction computed on the indefinite Stiefel manifold. Meanwhile, the indefinite QR matrix factorization,  a generalization of the classical QR factorization in which the factor $Q$ is orthogonal with respect to an inner product, generally indefinite, is no longer a new topic. Indeed, Singer, Singer, and Aihara \cite{SingerSinger2000,Singer2006} analyzed the perturbation and round-off error of the factorization $B=P_1QRP_2^*$ where $P_j, j=1,2$ are permutation matrices, $Q$ are $J$-orthogonal with the signature matrix $J=\diag(\pm 1)$. Rozlo\v{z}n\'{i}k et al. \cite{RozDS15} proposed a Cholesky based method for the same QR factorization in which $Q$ is orthogonal with respect to a bilinear (possibly indefinite) form. It is however emphasized that in these works, the signs of the diagonal entries in $\diag(\pm 1)$ were not a priori fixed, rather depending upon the matrix to be factorized. In the situation we address, the feasibility can be referred to as \emph{$(A,J)$-orthogonality}, i.e., it holds $Q^TAQ = J$, where $A$ and $J$ are given a priori and that $J$ is not necessarily in diagonal form. This key difference will complicate not only the computational procedure but also theoretical discussion, namely, the existence and uniqueness of the factorization. 

In this paper, to enrich the tools for and gain better the feasibility in optimization on the indefinite Stiefel manifold, we first revisit the indefinite QR factorization in the $(A,J)$-orthogonality setting, henceforth referred to as the \emph{iQR factorization}. Specifically, we establish conditions for the existence and uniqueness of the factorization $B=QR$ where $Q$ is $(A,J)$-orthogonal and $R$ is an upper triangular matrix with positive diagonal. Then, we obtain a retraction based on this factorization and discuss how to compute it. We go further by deriving a formula for the differentiated iQR retraction and computing the retraction inverse. These two mappings allow properly transporting tangent vectors from one tangent space to another which in turn enables Riemannian conjugate gradient (RCG), another first-order optimization method. It is worth to note that RCG was also mentioned in the numerical examples presented in \cite{Sato2026} without specifying how tangent vectors are transported. (Most probably the one based on the orthogonal projection \cite[sect. 8.1.3]{AbsiMS08} has been used since it does not require any further formulation.) We then verify these new tools for the RGD and RCG schemes in several numerical examples.

The rest of the paper is organized as follows. After introducing our notation, we revisit the iQR factorization topic in a new setting and derive the condition for its existence and uniqueness in section~\ref{sec:iQR}. Then, a new retraction based on the iQR factorization on $\iSt_{A,J}(k,n)$ is constructed in section~\ref{sec:iQR-retraction}. Differentiated iQR retraction and the inverse are derived in section~\ref{sec:VecTrans}. In section~\ref{sec:1st_solver}, we propose employing the derived retraction and vector transport mappings in the RGD and RCG optimization algorithms. They are then numerically tested with models of both synthetic and practical data in section~\ref{sec:numer}.

\paragraph{Notation}\label{ssec:Notation} We write $\mathbb{R}^{m\times n}$($\mathbb{R}^{m\times n}_*$) to mean the set of $m\times n$ real (full-rank) matrices and $\symset(n)$($\SPD(n)$) the set of $n\times n$ symmetric(symmetric positive-definite (spd)) matrices. We use an uppercase letter to denote a matrix and usually the corresponding lowercase letter for its entries except for the matrix $J=(\theta_{ij})$. Specifically, $I_m$ is the $m\times m$ identity matrix. For $U = (u_{ij})_{m\times n}\in \mathbb{R}^{m\times n}$, 
let $U_{h_1:h_2,c_1:c_2}$ represent the submatrix of $U$ extracted from the $h_1$-th row to the $h_2$-th row and $c_1$-th column to the $c_2$-th column; specifically, the $j\times j$ leading principal submatrix and the submatrix consisting of the first $j$ columns of $U$ are respectively written as $U_j$ and $U_{1:j}$. Meanwhile, the submatrix as a column/row vector is also denoted by lowercase, e.g., $u_{1:i,j}$ is the column vector consisting of the first $i$ entries of the $j$-th column of $U$. Additionally, let $\tr(U)$, $\|U\|$, and $\|U\|_2$  denote the trace of $U$, the Frobenius norm, and spectral norm, respectively, and $\det(U)$ the determinant of $U$ which makes sense only in the case that $m=n$. We also denote by $\langle \cdot ,\cdot \rangle$ the Euclidean inner product and $|\cdot|$ the absolute value of a number.  Whereas $\mathrm{D}F(X)$ is the Fr\'{e}chet derivative of the mapping $F$ between two Banach spaces and $\dot{W}$ means the ordinary derivative of the continuously differentiable $t$-dependent function $W(t)$.

\section{Indefinite QR matrix factorization revisited}\label{sec:iQR}
We will start with the existence of the uniqueness of the factorization. 
First, it is about the agreement of the signs of the minors of $J$ and that of the Gram matrix generated from the considered matrix with respect to the bilinear form defined by $A$.

\begin{proposition}\label{prop:ExistUnique}
	Given matrices $A,J$ as in \eqref{eq:istkn}, and  $B\in\mathbb{R}^{n\times k}_*$. Let us set $M\coloneq B^TAB$. Then, $B$ has a unique iQR factorization if and only if it holds that
	\begin{equation}\label{eq:ExistUnique_cond}
		\det M_{j}\det J_{j}>0,
		\quad \mbox{for all} \quad j=1,\ldots,k.
	\end{equation}
\end{proposition}
\begin{proof}
	Assume that $B=QR$
	is the unique QR-like factorization of $B$. Then $M=B^T A B=R^TJR.$ Consequently, the equality holds for every leading principal submatrices. Taking the upper triangular pattern of $R$ into account, this means that 
	\begin{equation}\label{eq:prop:ExistUnique_1}
		M_{j} = R_{j}^TJ_{j}R_{j}\quad \mbox{for each}\quad j=1,\ldots,k.
	\end{equation}
	To delve into this relation, let us write
	$$
	J_{j}=
	\begin{bmatrix}
		J_{j-1} & \theta_{1:j-1,j}\\
		\theta_{1:j-1,j}^T & \theta_{jj}
	\end{bmatrix},
	\quad
	R_{j} =
	\begin{bmatrix}
		R_{j-1} & r_{1:j-1,j}\\
		0 & r_{jj}
	\end{bmatrix}.
	$$
	Then the equality \eqref{eq:prop:ExistUnique_1} gives 
	\begin{align}
		m_{11}&=r_{11}^2\theta_{11}, \label{eq:prop:ExistUnique_2}\\
		m_{1:j-1,j}
		&=R_{j-1}^T J_{j-1}r_{1:j-1,j}
		+R_{j-1}^T\theta_{1:j-1,j}r_{jj}, \label{eq:prop:ExistUnique_3}\\
		m_{jj}
		&=
		\begin{bmatrix}r_{1:j-1,j}^T & r_{jj}\end{bmatrix}
		\begin{bmatrix}
			J_{j-1} & \theta_{1:j-1,j}\\
			\theta_{1:j-1,j}^T & \theta_{jj}
		\end{bmatrix}
		\begin{bmatrix}r_{1:j-1,j}\\ r_{jj}\end{bmatrix}. \label{eq:prop:ExistUnique_4}
	\end{align}	
	
	Now, we prove \eqref{eq:ExistUnique_cond} by induction on $j$. For $j=1$, the unique positive solution to equation \eqref{eq:prop:ExistUnique_2} yields  $m_{11}\theta_{11}>0$ which also means that $\det M_1\det J_1>0.$ Assume now that \eqref{eq:ExistUnique_cond} holds for $j-1$ where $j\geq 2$. In particular, $M_{j-1}$ and $J_{j-1}$ are invertible, and consequently $R_{j-1}$ is so due to \eqref{eq:prop:ExistUnique_1}. From \eqref{eq:prop:ExistUnique_3}, we obtain that
	\begin{equation}\label{eq:prop:ExistUnique_5}
		r_{1:j-1,j}
		=J_{j-1}^{-1}R_{j-1}^{-T}m_{1:j-1,j}
		-J_{j-1}^{-1}\theta_{1:j-1,j}r_{jj}.
	\end{equation}
	Substituting \eqref{eq:prop:ExistUnique_5} into \eqref{eq:prop:ExistUnique_4} yields
	\begin{equation*}
		m_{jj}-m_{1:j-1,j}^T M_{j-1}^{-1}m_{1:j-1,j}
		=
		\left(\theta_{jj}
		-\theta_{1:j-1,j}^T J_{j-1}^{-1}\theta_{1:j-1,j}\right)r_{jj}^2,
	\end{equation*}
	which is rewritten in terms of Schur complements (see, e.g., \cite{Punta05}) as $$M_j/M_{j-1}=(J_j/J_{j-1})r_{jj}^2.$$
	Since $r_{jj}>0$, it follows that $(M_j/M_{j-1})(J_j/J_{j-1})>0.$
	In view of the determinant formula for Schur complements (see, e.g., \cite[Thm. 1.1]{HornZ05}), we get
	$$
	\left(\frac{\det M_j}{\det M_{j-1}}\right)
	\left(\frac{\det J_j}{\det J_{j-1}}\right)>0.
	$$
	Combining this with the induction hypothesis gives $\det M_j\det J_j>0.$ Thus the necessity is proved.
	
	Conversely, assume that \eqref{eq:ExistUnique_cond} holds. 
	We will construct matrices $Q$ and $R$ such that $B=QR$ is the unique iQR factorization of $B$. Accordingly, the unknown upper triangular matrix $R=(r_{ij})_{k\times k}$, , if it and $Q$ exist, must satisfy $M_j=R_j^T J_j R_j$ for $j=1,\ldots,k.$
	Equivalently, its entries satisfy the recursive system \eqref{eq:prop:ExistUnique_2}, \eqref{eq:prop:ExistUnique_3}, and \eqref{eq:prop:ExistUnique_4}. Note from the assumption that both $M_j$ and $J_j$ are invertible for every $j=1,\ldots,k$. For $j=1$, equation \eqref{eq:prop:ExistUnique_2} uniquely determines
	$$
	r_{11}=\left(\frac{m_{11}}{\theta_{11}}\right)^{1/2}>0.
	$$
	For each $j\geq 2$, equation \eqref{eq:prop:ExistUnique_3} gives
	\begin{equation}\label{eq:prop:ExistUnique_6}
		r_{1:j-1,j}
		=J_{j-1}^{-1}R_{j-1}^{-T}m_{1:j-1,j}
		-r_{jj}J_{j-1}^{-1}\theta_{1:j-1,j}. 
	\end{equation}
	Substituting this expression into \eqref{eq:prop:ExistUnique_4} gives
	\begin{equation}\label{eq:prop:ExistUnique_7}
		m_{jj}-m_{1:j-1,j}^T M_{j-1}^{-1}m_{1:j-1,j}
		=
		\left(\theta_{jj}
		-\theta_{1:j-1,j}^T J_{j-1}^{-1}\theta_{1:j-1,j}\right)r_{jj}^2
	\end{equation}
	or in other words $M_j/M_{j-1}=(J_j/J_{j-1})r_{jj}^2.$ According to the assumption and \cite[Thm. 1.1]{HornZ05} again, $M_j/M_{j-1}$ and $J_j/J_{j-1}$ share the same sign and therefore \eqref{eq:prop:ExistUnique_7} allows a unique positive solution
	$$
	r_{jj}=\left(\frac{M_j/M_{j-1}}{J_j/J_{j-1}}\right)^{1/2}>0
	$$
	for each $j\geq 2$. Consequently, \eqref{eq:prop:ExistUnique_6} delivers a unique $r_{1:j-1,j}$. Thus, the recursive system \eqref{eq:prop:ExistUnique_2}-\eqref{eq:prop:ExistUnique_4} uniquely determines the upper triangular matrix $R$ with positive diagonal.
	
	The nonsingularity of $R$ allows us to define $Q=BR^{-1}$ by which it holds that
	$$Q^TAQ=R^{-T}B^TABR^{-1}=R^{-T}MR^{-1}=J.$$
	This also proves the sufficiency.
\end{proof}

In the standard QR factorization, the condition~\eqref{eq:ExistUnique_cond} naturally holds due to the facts that $J=I$ and $M$ is spd. 
Compared to \cite[Thm. 2.1]{RozDS15}, the situation mentioned in Proposition~\ref{prop:ExistUnique} is a bit more sophisticated in the sense that 
not only whether the leading principal minors vanish or not but also their signs matter. 
\begin{remark}\label{rem:Jassumption}
	It is essential for the unique existence of the iQR factorization, besides the requirements initially mentioned in \eqref{eq:istkn}, that all leading principal minors of matrix $J$ must be nonzero. 
	This condition is automatically fulfilled in the Stiefel and generalized Stiefel manifold setting as $J=I$, or when $J= \diag(\pm 1)$ as in the case of $J$-orthogonal group for instance. In the circumstance of indefinite Stiefel manifold, these minors need not to be nonzero. In those cases, the factorization can be nonunique as shown in the following example.  Let us consider $A = \diag(1,1,-1), J = \left[\begin{smallmatrix}
		0&-1\\-1&0
	\end{smallmatrix}\right]$. It holds for
	$$B =\begin{bmatrix}
		3& 12\\4&5\\5&13 
	\end{bmatrix},\  Q =\begin{bmatrix}
		1& 4\\4/3&5/3\\5/3&13/3
	\end{bmatrix},\ R = \begin{bmatrix}
		3&0\\0 &3
	\end{bmatrix},\ \tilde{Q} =\begin{bmatrix}
		3& 4/3\\4&5/9\\5&13/9
	\end{bmatrix},\ \mbox{and}\ \tilde{R} = \begin{bmatrix}
		1&0\\0 &9
	\end{bmatrix}
	$$
	that $B = QR = \tilde{Q}\tilde{R}$ and that $Q^TAQ = \tilde{Q}^TA\tilde{Q} = J$. That is, an iQR factorization of $B$ exists but it is not unique at all.
	
	Therefore, we assume throughout this paper that the condition
	\begin{equation}\label{eq:leading-minorsJ}
		\det J_j\neq 0,
		\qquad j=1,\ldots,k.
	\end{equation}
	always holds for the indefinite Stiefel manifold $\iSt_{A,J}(k,n)$. 
\end{remark}

\begin{figure}[t]
	\centering
	\includegraphics[width=\textwidth]{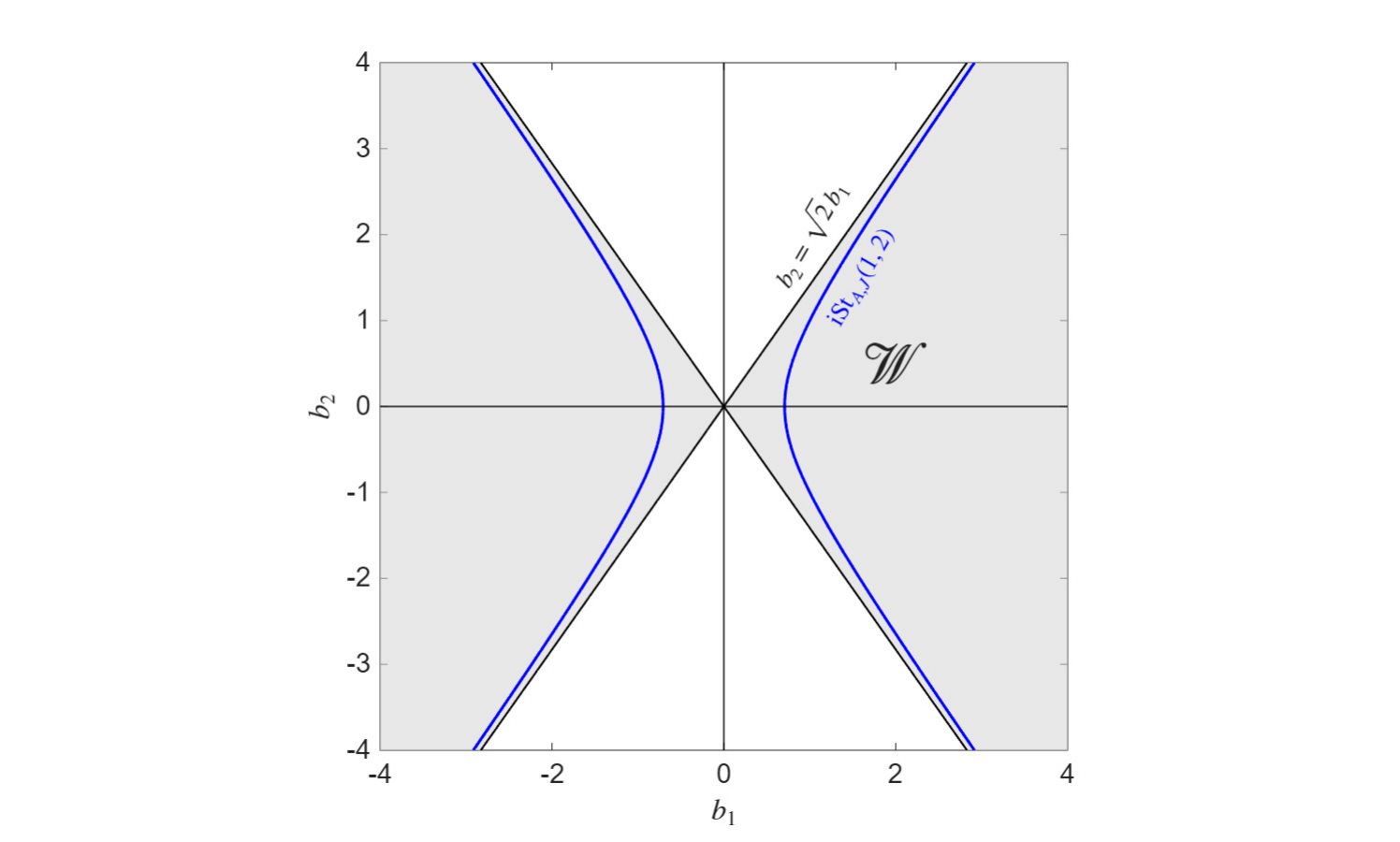}
	\caption{The domain $\mathscr{W}$ of matrix $B = (b_1,b_2)^T$ that has a unique iQR factorization with respect to $A = \left[\begin{smallmatrix}
			2 &0\\0 &-1
		\end{smallmatrix}\right], J = 1$\label{fig:domainW}.}
\end{figure}

It can be seen from Proposition~\ref{prop:ExistUnique} that the set 
\begin{equation}\label{eq:Wset}
	\mathscr{W}:=\{B\in \mathbb{R}^{n\times k}_*\ :\ B\mbox{ has a unique iQR factorization}\}
\end{equation}
is open in $\Rbnk$. In Figure~\ref{fig:domainW}, we illustrate for the case that $A = \left[\begin{smallmatrix}
	2 &0\\0 &-1
\end{smallmatrix}\right], J = 1$ the set $\mathscr{W}$ (gray) of $B\in \mathbb{R}^{2\times 1}_*$ having the iQR factorization. Instead of the whole plane with the origin excluded as in the conventional QR factorization, it is the interior part of the cone $2b_1^2 = b_2^2$.  

Taking into account the motivation of this work, we consider next the special form of $B$ as the sum of two matrices representing a tangent vector and its contact point. First, for each $X\in \iSt_{A,J}(k,n)$, it holds that $X\in \mathscr{W}$ due to the unique trivial factorization $X = XI_k$. Hence, there is an open neighborhood of $X$ in $\mathbb{R}^{n\times k}_*$, especially the intersection of this neighborhood with the set $\{X+Z\ : \ Z\in T_X\iSt_{A,J}(k,n)\}$, in which the factorization uniquely exists. The following statement uniformly ensures this. 
\begin{proposition}\label{prop:neighborhood1}
		Given $A,J$ as in \eqref{eq:istkn} and set
		\begin{equation}\label{eq:radius1}
			\delta := \left(\dfrac{\min_{1\leq j\leq k}\left\{\sigma_{\min}(J_j)\right\}}{\|A\|_2}\right)^{1/2},
		\end{equation}
		where $\sigma_{\min}(\cdot)$ denotes 
		the smallest singular value. 
		Then, for any $X\in\iSt_{A,J}(k,n),$ its holds that
		\begin{equation*}
			\left\{X+Z\ : \ Z\in T_X\iSt_{A,J}(k,n), \|Z\|_2 <\delta\right\} \subset \mathscr{W}. 
		\end{equation*}
		That is, any $X+Z$ determined as above has a unique iQR factorization.
\end{proposition}

\begin{proof}
	From Proposition~\ref{prop:ExistUnique} with $M = (X+Z)^TA(X+Z)$, we will bound the norm of $Z$ within which $\det M_j$ shares the same sign with $\det J_j$ for all $j=1,\ldots,k$. 
	
	Taking into account the tangential condition of $Z$ \cite[Prop. 2.4]{TiepSon2026}, we can simplify $M$ into $J + Z^TAZ$ and the condition \eqref{eq:ExistUnique_cond} into
	\begin{equation}\label{eq:detdet1}
		\det(J_{j}+Z_{1:j}^TAZ_{1:j})\det J_{j}>0,
		\quad \mbox{ for } j=1,\ldots,k.
	\end{equation}
In view of Neumann series theorem, if
		\begin{equation*}
			\|Z_{1:j}^TAZ_{1:j}\|_2<\frac{1}{\|J_j^{-1}\|_2} = \sigma_{\min}(J_j),
		\end{equation*}
		then $\det(J_{j}+tZ_{1:j}^TAZ_{1:j})\neq 0$ for any $t\in [0,1]$. By the continuity of the determinant function with respect to $t$, $\det(J_{j}+Z_{1:j}^TAZ_{1:j})$ shares the same sign with $\det(J_{j})$, for any $j=1,\ldots,k$. Moreover, if we choose $Z\in T_X\iSt_{A,J}(k,n)$ such that
		\begin{equation*}
			\|Z\|_2 ^2 < \delta^2 \leq \dfrac{\sigma_{\min}(J_j)}{ \|A\|_2},
		\end{equation*}
		it follows that
		\begin{equation*}
			\|Z_{1:j}^TAZ_{1:j}\|_2 \leq \|Z_{1:j}\|_2^2\|A\|_2 \leq \|Z\|_2^2\|A\|_2 < \sigma_{\min}(J_j).
		\end{equation*}
		The statement then follows.
\end{proof}
\begin{remark}
The bound \eqref{eq:radius1} for $\|Z\|_2$ for the existence of the iQR factorization of $X+Z$ is in general smaller than the bound $\left(\sigma_{\min}(J)/\| A\|_2\right)^{1/2}$ for the polar decomposition obtained in \cite[Thm. 3]{PengGao2026} applied to $\iSt_{A,J}(k,n)$. Particularly, if $J$ is spd, in view of the Cauchy eigenvalue interlacing theorem, the two bounds are identical due to the fact that $\sigma_{\min}(J) \leq \sigma_{\min}(J_j)$ for any $j=1,\ldots,k$.
\end{remark}

For the model mentioned in Figure~\ref{fig:domainW}, according Proposition~\ref{prop:neighborhood1}, for all $Z\in T_X\iSt_{A,J}(k,n)$ such that $\|Z\|_2 < 1/\sqrt{2}$, the matrix $X+Z$ has a unique iQR factorization for any $X\in\iSt_{A,J}(k,n)$. Now, to investigate the bound with this very model at each point, we parameterize any point $X$ on this manifold as $(t,\sqrt{2t^2-1})$ for $t\geq \sqrt{2}/2$. Then, $Z=(z_1,z_2)\in T_X\iSt_{A,J}(k,n)$ if $z_1 = \frac{\sqrt{2t^2-1}}{2t}z_2$. Accordingly, the criterion \eqref{eq:detdet1} for the unique factorizability becomes
$1 + 2z_1^2-z_2^2 = 1-\frac{1}{2t^2}z_2^2 >0 $
which is equivalent to $2t^2>z_2^2$. This condition and the fact that the function $\frac{\sqrt{2t^2-1}}{2t}$ is strictly increasing on $[\sqrt{2}/2,+\infty)$ imply that the smallest radius for which $X+Z$ has a unique iQR factorization is when $t = \sqrt{2}/2$, i.e., at the two vertices of the hyperbola $\iSt_{A,J}(1,2)$. Namely, at $X=(\pm \sqrt{2}/2, 0)$, for any $Z\in T_X\iSt_{A,J}(k,n)$ such that $\|Z\|_2<1$, $X+Z$ has a unique iQR factorization. That says for this model, our theoretical bound $1/\sqrt{2}$ is not so far from the actual bound. 

\section{iQR factorization based retraction}\label{sec:iQR-retraction} Retraction on a Riemannian manifold is a mapping that associates a tangent vector at point $X$ with a point $Y$ on the manifold in a proper way that enables line search in feasible optimization methods. A general formal definition is given in \cite[Def. 4.1.1]{AbsiMS08}. 
Namely, a retraction on $\iSt_{A,J}(k,n)$ is smooth mapping $\RX$ from the tangent bundle $T\iSt_{A,J}(k,n)\coloneqq \bigcup_{X\in\iSt_{A,J}(k,n)}T_X\iSt_{A,J}(k,n)$ to $\iSt_{A,J}(k,n)$ verifying two following conditions for all $X\in\iSt_{A,J}(k,n)$:
\begin{align*}
	&\RZ(0) = X, \mbox{ where } 0 \mbox{ is the origin of } T_X\iSt_{A,J}(k,n),\\
	& \restr{\ddt\RZ\left(tZ\right)}{t=0}
	= Z \mbox{ for all } Z\in T_X\iSt_{A,J}(k,n),
\end{align*}
where $\RZ$ is the restriction of $\RX$ to $T_X\iSt_{A,J}(k,n).$

In the case of the indefinite Stiefel manifold $\iSt_{A,J}(k,n)$ viewed as an embedded manifold of $\Rbnk$ (see \cite{TiepSon2026,TiepAOS2026} for details), matrix factorization is a framework for constructing a retraction. 
To propose a retraction on $\iSt_{A,J}(k,n)$ using the factorization discussed above, given a matrix $B\in \Rbnk$, we denote by $\qr(B)$ the factor $Q\in\iSt_{A,J}(k,n)$ of the unique iQR factorization $B=QR$. Similar to the QR retraction on the Stiefel manifold and the SR retraction on the symplectic Stiefel manifold, retraction of a vector  $Z\in T_X\iSt_{A,J}(k,n)$ can be formulated by factorizing the sum $X+Z$. The theoretical justification is due to \cite[Prop. 4.1.2]{AbsiMS08} whose details are given in the following. 
\begin{proposition} \label{prop:qr_retration}
	Given $X\in \iSt_{A,J}(k,n)$ and $Z\in T_X\iSt_{A,J}(k,n)$. 
	The mapping $\RX^{\qr}:T\iSt_{A,J}(k,n)\longrightarrow\iSt_{A,J}(k,n)$ which is given by $\RZ^{\qr}(Z) = \qr(X+Z)$ defines a retraction on $\iSt_{A,J}(k,n).$ 
\end{proposition}
\begin{proof}
	Let us denote by $\mathcal{T}_{+}(k)$ the set of all $k\times k$ upper triangular matrices whose diagonal entries are positive. It is an open set of the vector space of all upper triangular matrices $\mathcal{T}(k)$ of size $k\times k$. Hence, it is an open submanifold of $\mathcal{T}(k)$ and $\dim\mathcal{T}_{+}(k) = k(k+1)/2.$ Moreover, the set $\mathscr{W}$ defined in \eqref{eq:Wset} is an open submanifold of $\R_{*}^{n\times k}$ with $\dim \mathscr{W}=nk.$ It is worth to note from \cite[Prop. 2.2]{TiepSon2026} that $\dim \iSt_{A,J}(k,n) = nk - k(k+1)/2$ which immediately implies that
	$\dim \iSt_{A,J}(k,n) +\dim\mathcal{T}_{+}(k)=\dim \mathscr{W}.$
	
	We define the map $\phi: \iSt_{A,J}(k,n)\times \mathcal{T}_{+}(k)\longrightarrow \mathscr{W}$ by $\phi(Q,R)=QR$. Obviously, $\phi(Q,I) = Q$. We will now show that $\phi$ is a diffeomorphism. On the  one hand, the map $\phi$ is smooth. On the other hand, its inverse $\phi^{-1}$, defined on the whole $\mathscr{W}$, is nothing else but the process of computing the factors $Q$ and $R$ in the iQR factorization described in the proof of Proposition~\ref{prop:ExistUnique}; they consist of four basic arithmetic operations and therefore $\phi^{-1}$ is also smooth. Applying \cite[Prop. 4.1.2]{AbsiMS08}, it follows that 
	$$\RZ^{\qr}(Z) := \qr(X+Z) = \pi_1\left(\phi^{-1}(X+Z)\right) $$
	and therefore
	$\RZ^{\qr}$ is a retraction on $\iSt_{A,J}(k,n).$
\end{proof}
\begin{algorithm}[t]
	\caption{iQR factorization based retraction}
	\label{alg:iQR_retr_GS}
	\begin{algorithmic}[1]
		\REQUIRE Matrices $X\in \iSt_{A,J}(k,n),
		Z\in T_X\iSt_{A,J}(k,n)$ and $\rho \in (0,1)$. 
		\ENSURE Matrix $Q$ and $\alpha \in (0,1)$ such that $Q =\RZ^{\qr}(\alpha Z)$.
		\STATE \textbf{Initialization:} $\textit{iter}\coloneq 0, Z\coloneq Z_0,\mathrm{FLAG} \coloneq 0.$
		\WHILE{$\mathrm{FLAG} = 0$}
		\STATE $B = [b_1,\ldots,b_j] \coloneq X+Z.$
		\FOR{$j=1,...,k$}
		\STATE $m_{jj}\coloneq b_j^TAb_j,
			\displaystyle\gamma_{11}\coloneq \frac{m_{11}}{\theta_{11}}.$\\
			$m_{1:j-1,j}\coloneq B_{1:j-1}^TAb_j$ and $\displaystyle\gamma_{jj}\coloneq\frac{m_{jj}-m_{1:j-1,j}^TM_{j-1}^{-1}m_{1:j-1,j}}{\theta_{jj}-\theta_{1:j-1,j}^TJ_{j-1}^{-1}\theta_{1:j-1,j}}$ if $j\geq 2.$
		\IF{$\gamma_{jj}\leq 0$}
		\STATE{$\textit{iter}\coloneq \textit{iter}+1,Z\coloneq \rho Z.$ Exit the for-loop.}
		\ELSE
		\STATE{$r_{jj}\coloneq\sqrt{\gamma_{jj}}.$ }
		\ENDIF
		\STATE$u_1\coloneq b_1.$\\
			${r_{1:j-1,j} \coloneq J_{j-1}^{-1}\left( R_{j-1}^{-T}	m_{1:j-1,j} - r_{jj}\theta_{1:j-1,j}\right), u_j\coloneq b_j - Q_{1:j-1}r_{1:j-1,j}\mbox{ if }j\geq 2.}$\\
			$q_j\coloneq u_j/r_{jj}.$
		\ENDFOR
		\IF{$j=k$}
		\STATE{The procedure succeeds. Exit the while-loop.}
		\ENDIF
		\ENDWHILE
		\STATE $\alpha = \rho^{iter}$;
		\RETURN $\alpha, Q.$
	\end{algorithmic}
\end{algorithm}

According to Proposition~\ref{prop:neighborhood1}, $\RZ^{\qr}$ is defined in an open ball in $T_X\iSt_{A,J}(k,n)$ centered at $0_X\in T_X\iSt_{A,J}(k,n)$ whose radius is independent of $X\in\iSt_{A,J}(k,n)$. Nevertheless, unlike the QR factorization based retraction on Stiefel manifold (see, e.g.,\cite[Ex. 4.1.3]{AbsiMS08} and \cite[sect. 7.3]{Boumal23}), it is not globally defined. A similar result for the retraction on the symplectic Stiefel manifold can be found in \cite[Thm. 3.2]{GSS24}. 

Now, we move our discussion to implementation. In actual application, e.g., as a part of Riemannian gradient descent scheme \cite[sect. 5]{TiepSon2026},  given $Z = -\gradm f(X)$, one is asked to compute $\RZ^{\qr}(\gamma Z) = \qr(X + \gamma Z)$, possibly several times during the backtracking process. Meanwhile, Proposition~\ref{prop:neighborhood1} tells us that, in order to be well-defined, the norm of the tangent term should not be large. Principally, one can use \eqref{eq:radius1} to ensure the unique existence of factorization of $X+Z$ but this bound might unnecessarily shrink down the step length in the line search and be costly for large-scale problems. Observing that the condition~\eqref{eq:ExistUnique_cond} can be tested during factorization with almost no extra cost, we choose to include a scaling step once \eqref{eq:ExistUnique_cond} is violated.  We present in Algorithm~\ref{alg:iQR_retr_GS} a procedure to compute the so-called \emph{iQR retraction} employing the Gram-Schmidt process. Its counterparts for the diagonal matrix whose diagonal entries are either $1$ or $-1$ can be found in \cite[Alg. 3, Alg. 4]{RozDS15}. 

\section{Transporting tangent vectors based on iQR retraction}
\label{sec:VecTrans}Riemannian conjugate gradient (RCG) is a first-order method which is practically shown to be usually faster than the RGD to reach a solution. Since two tangent vectors respectively belong to two different tangent spaces are involved in its update step, it is required to transport one vector to the other space so that they can be added. An ideal way is using a parallel translation \cite[sect. 5.4]{AbsiMS08}. However, this tool is not always available and computationally tractable. Vector transport is a simplified substitute whose formal definition was given in \cite[Def. 8.1.1]{AbsiMS08}.
There are several ways to construct a vector transport; see \cite[sect. 8.1]{AbsiMS08} for details. Here, we are interested in the differentiated iQR retraction. 
Namely, for $U,V\in T_X\iSt_{A,J}(k,n)$, 
the vector transport as the differentiated iQR retraction of $V$ along $U$, denoted by $\T_U^{\mathrm{dqr}}[V]$, is the image of $V$ via the Fr\'{e}chet derivative at $U$ of the iQR retraction, $\mathrm{D}\RZ^{\qr}(U)[V]$, or equivalently,
$$\T_U^{\mathrm{dqr}}[V] = \frac{\d}{\d t}\RZ^{\qr}(U+tV)|_{t=0}.$$
Note by definition that $\T_0^{\mathrm{dqr}}[V] = V$ and $\T_U^{\mathrm{dqr}}[V] \in T_{\RZ(U)}\iSt_{A,J}(k,n)$. An explicit formula for $\T_U^{\mathrm{dqr}}[V]$ will be given in subsection~\ref{subsec:iQRdiff}. It turns out that vector transport is not the only means to transport vectors in a RCG scheme. Zhu and Sato showed in \cite{ZhuS20} that inverting a retraction can also transport the tangent vector in an appropriate way to do the job although it is not a vector transport as stated in \cite[Def. 8.1.1]{AbsiMS08}. We will therefore discuss how to invert the iQR retraction in the second subsection for this purpose.
\subsection{Vector transport as differentiated retraction}\label{subsec:iQRdiff}
Following \cite[Exam.~8.1.5]{AbsiMS08}, we will differentiate the retraction constructed in section~\ref{sec:iQR-retraction} to derive a formula for the vector transport on the indefinite Stiefel manifold $\iSt_{A,J}(k,n)$.
\begin{proposition}
	Let $U,V\in T_X\iSt_{A,J}(k,n)$ be given. The vector transport derived by differentiating the iQR retraction can be expressed as
	\begin{equation*}
		\begin{aligned}
			\T^{\mathrm{dqr}}_U [V] 
			=  &  \;\RZ(U)\jskew\left( \RZ(U)^{+}V\left( \RZ(U)^{+}(X+U)\right)^{-1}\right)\\
			&+ \Big(I_n-\RZ(U)\RZ(U)^{+}\Big)V\Big(\RZ(U)^{+}(X+U)\Big)^{-1}
		\end{aligned}
	\end{equation*}
	where $M^+ = JM^TA$ for any $n\times k$ matrix $M$.
\end{proposition}  
\begin{proof}
	Let $Y\in \mathscr{W}$ and $V\in T_Y\mathscr{W}.$ Assume that $t\longmapsto \Gamma(t)$ is a curve in $\mathscr{W}$ satisfying $\Gamma(0)= Y,$ $\dot{\Gamma}(0)=V,$ and $\Gamma(t) = X(t)R(t)$ is the iQR factorization. Differentiating both sides of this decomposition yields
	\begin{equation}\label{eq:dot_Gamma}
		\dot{\Gamma} = \dot{X}R+X\dot{R}.
	\end{equation}
	It is noteworthy that for $X\in\iSt_{A,J}(k,n)$, there holds $X^+X = I_k$. Multiplying \eqref{eq:dot_Gamma} on the left by $I_n-XX^{+}$ and on the right by $R^{-1}$ yield
	\begin{equation}\label{eq:dot_Gamma2}
		(I_n-XX^{+})\dot{\Gamma}R^{-1} 
		=  (I_n-XX^{+})\dot{X}. 
	\end{equation}
	Similarly, multiplying \eqref{eq:dot_Gamma} on the left by $X^{+}$ and on the right by $R^{-1}$ gives
	\begin{equation}\label{eq:dot_Gamma3}
		X^{+}\dot{\Gamma}R^{-1} = X^{+}\dot{X} + \dot{R}R^{-1}.
	\end{equation}
	By definition, $\dot{X}$ belongs to $T_X\iSt_{A,J}(k,n)$. 
	Using the explicit form \cite[Prop. 2.4(16b)]{TiepSon2026} for $\dot{X}$ implies that the first term on the right-hand side of \eqref{eq:dot_Gamma3}, henceforth denoted by $H = (h_{ij})_{k\times k}$ for ease of presentation, is \emph{$J$-skew-symmetric}, i.e., there holds  $(JH)^T = -JH$.
	Now, we are going to show how to uniquely determine this term,  from the left-hand side of \eqref{eq:dot_Gamma3}. Because $\dot{R}R^{-1}$ is upper triangular, the strictly lower part of $H$ is equal to that of $X^{+}\dot{\Gamma}R^{-1}$. The upper triangular part of $H$ can be computed recursively column by column using the $J$-skew-symmetry condition as follows.  Indeed, for the $j$-th column of $H$, we only need to compute the first $j$ entries, using the known ones determined from the previous steps. First, 
	\begin{equation}\label{eq:linsys_dqr_1}
		h_{11} = -\theta_{1,2:k}h_{2:k,1}/\theta_{11}.
	\end{equation}
	Then for each $j = 2,\ldots,k$, one solves the linear equation
	\begin{equation}\label{eq:linsys_dqr_2}
		J_{j}h_{1:j,j} = -[\theta_{j,1:k}H_{1:j-1}\ 0]^T - J_{1:j,j+1:k}h_{j+1:k,j}
	\end{equation}
	to get the unknown part of the $j$-th column of $H$. One can see that \eqref{eq:linsys_dqr_1} and \eqref{eq:linsys_dqr_2} admit a unique solution thanks to condition \eqref{eq:leading-minorsJ}. For the sake of reference, we will write  $\jskew(X^{+}\dot{\Gamma}R^{-1})$ to mean the matrix $X^{+}\dot{X}$ computed as above. 
	From this fact and the equality \eqref{eq:dot_Gamma2}, one can express the identity $\dot{X} =  XX^{+}\dot{X} +(I_n-XX^{+})\dot{X}$ as
	\begin{equation*}
		\dot{X} 
		= X\jskew(X^{+}\dot{\Gamma}R^{-1})+ (I_n-XX^{+})\dot{\Gamma}R^{-1}.
	\end{equation*}
	Therefore,
	\begin{align*} 
		\Df\qr(Y)[V] = &\; \qr(Y) \jskew\left(\qr(Y)^{+}V\left(\qr(Y)^{+}Y\right)^{-1}\right)\\
		&+ \left(I_n-\qr(Y)\qr(Y)^{+}\right)V\left(\qr(Y)^{+}Y\right)^{-1}.
	\end{align*}
	Especially, for $U,V\in T_X\iSt_{A,J}(k,n),$ we obtain that
	\begin{align*}
		\T^{\mathrm{dqr}}_U [V] = &\; \Df\RZ(U)[V] \\
		=&\;  \Df\qr(X+U)[V] \\
		=  &  \;\RZ(U)\jskew\left( \RZ(U)^{+}V\left( \RZ(U)^{+}(X+U)\right)^{-1}\right)\\
		&+ \Big(I_n-\RZ(U)\RZ(U)^{+}\Big)V\Big(\RZ(U)^{+}(X+U)\Big)^{-1}.
	\end{align*}
\end{proof}

\subsection{Inverting iQR retraction}
Given two points $X,Y\in \iSt_{A,J}(k,n)$. We seek a vector $Z\in T_X\iSt_{A,J}(k,n)$ such that $\RX_X^{\mathrm{qr}}(Z)=Y.$ That is, we are about to compute the inverse mapping $(\RX_X^{\mathrm{qr}})^{-1}(Y)=Z.$  By the definition of the iQR retraction, this is equivalent to requiring $\operatorname{qr}(X+Z)=Y.$ 
Thus, there must exist an upper triangular matrix
$$R = (r_{ij})\in\R^{k\times k},\quad r_{jj}>0,\quad j=1,\ldots,k,
$$
such that $X+Z=YR.$ Consequently, $(\RX_X^{\mathrm{qr}})^{-1}(Y)=YR-X.$ Hence the task reduces to finding an upper triangular matrix $R$ with positive diagonal entries such that $YR-X$ belongs to $T_X\iSt_{A,J}(k,n)$. Recall that
$$
T_X\iSt_{A,J}(k,n)	=	\left\{	Z\in\R^{n\times k}: Z^{T}AX+X^{T}AZ = 0\right\}.
$$
Accordingly, the imposed condition is given by 
\begin{equation*}
	(YR-X)^{T}AX + X^{T}A(YR-X)=0.
\end{equation*}
Since $X^{T}AX=J$, we obtain
\begin{equation}\label{eq:LyapunovEq}
	R^{T}Y^T AX	+ X^TAYR = 2J.
\end{equation}
Set $M = (m_{ij})_{k\times k}:=X^TAY $ 
and let  $J=(\theta_{ij})_{k\times k}.$ 
Since $Y^TAX=M^T,$ equation~\eqref{eq:LyapunovEq} may be written as
$$R^TM^T+MR=2J.$$
Taking into account the symmetry of $J$ and the upper triangular pattern of $R$, the preceding matrix equation is equivalent to the following scalar relations
$$
\sum_{\ell=1}^{i}m_{j\ell}r_{\ell i}
+
\sum_{\ell=1}^{j}m_{i\ell}r_{\ell j}
=
2\theta_{ij},
\qquad
1\leq i<j\leq k.
$$
Especially, for	$1\leq j\leq k$ it holds that $
\sum_{\ell=1}^{j}m_{j\ell}r_{\ell j} = \theta_{jj}$.
Equivalently,
\begin{equation}\label{eq:tag2}
	\left\{
	\begin{aligned}
		\sum_{\ell=1}^{j}m_{i\ell}r_{\ell j}
		&=
		2\theta_{ij}
		-
		\sum_{\ell=1}^{i}m_{j\ell}r_{\ell i},
		&& 1\leq i<j\leq k,
		\\[1ex]
		\sum_{\ell=1}^{j}m_{j\ell}r_{\ell j}
		&=
		\theta_{jj},
		&& 1\leq j\leq k.
	\end{aligned}
	\right.
\end{equation}
For each $j = 1,\ldots,k$, we define the column vector $s_j\in \R^j$ as 
$(s_j)_i := 2\theta_{ij} - \sum_{\ell=1}^{i}m_{j\ell}r_{\ell i}$ for $i = 1,\ldots,j-1$ and $(s_{j})_j:=\theta_{jj}$. 
With this notation, system~\eqref{eq:tag2} becomes
\begin{equation}\label{eq:tag3}
	M_jr_{1:j,j}=s_{j},
	\qquad
	j=1,\ldots,k.
\end{equation}
Notice that $s_{j}$ depends only on the previously computed columns $r_{1,1},\ldots,r_{1:j-1,j-1}$. Hence, the columns of $R$ can be determined successively.

Linear equations in~\eqref{eq:tag3} admit unique solutions if and only if $\det(M_j)\neq 0$ for $j=1,\ldots,k.$ Decompose $Y = X + (Y-X)$, with similar arguments as in the proof of Proposition~\ref{prop:neighborhood1}, we obtain that if $Y\in \iSt_{A,J}(k,n)$ such that 
\begin{equation}\label{eq:Inverse_neibor}
\|Y-X\| < \frac{\min_{1\leq j\leq k}\{\sigma_{\min}(J_j)\}}{\|AX\|_2},
\end{equation}
then linear systems \eqref{eq:tag3} have unique solutions. The condition \eqref{eq:Inverse_neibor} does unfortunately not guarantee the positivity of $r_{jj}$ for $j = 1,\ldots,k$. Nevertheless, note that if $Y=X$, \eqref{eq:LyapunovEq} admits the solution $R=I$ which possesses a diagonal of 1's. Therefore, with the same right-hand side, if $Y$ is close enough to $X$, by the continuity, one can expect that $R$ has a positive diagonal.

We discuss in subsection~\ref{subsect:RCG_Alg} how to use this inverse retraction in an RCG algorithm.

\section{Integrating retraction and vector transportation into first-order Riemannian optimization methods}\label{sec:1st_solver}
In this section, we employ the new ingredients developed in sections~\ref{sec:iQR-retraction} and~\ref{sec:VecTrans} for  some first-order optimization methods on $\iSt_{A,J}(k,n)$. Namely, we will introduce the iQR retraction $\RZ^{\qr}$ in RGD schemes, the vector transport $\T^{dqr}$ and the inverse retraction $(\RZ^{\qr})^{-1}$ in RCG schemes. 
\subsection{Riemannian gradient descent method}
In \cite{TiepSon2026,TiepAOS2026}, a RGD algorithm associated with different metrics and retractions was proposed. The main component of the algorithm is the update
\begin{equation}\label{eq:RGD_update}
	X_{(j+1)} = \RZi(\tau_j Z_{(j)}),
\end{equation}
where $\RZi$ is the retraction at $X_{(j)}$, $Z_{(j)} = -\grad(X_{(j)})$---negative Riemannian gradient associated with a metric, and $\tau_j$ is the step length that is determined to favor the convergence. For convenience, we repeat the main steps of the RGD method in Algorithm~\ref{alg:RGD} in which, instead of only the Cayley retraction and the one based on quasi-geodesic path, one can also use the iQR retraction. Here, the matrix $\Mx$ represents the chosen metric, $\gM$ and $\gradm$ are the corresponding metric and  Riemannian gradient (of a cost function), respectively. In this case, it is slightly noted that in step 8, $\tau_j$ must additionally be small so that the retraction $\RX_{X_j}^{\mathrm{dqr}}(\tau_jZ_{(j)})$ is computable. Due to the local well-definedness of $\RX^{\qr}$ (Proposition~\ref{prop:neighborhood1}), the global convergence of Algorithm~\ref{alg:RGD} is guaranteed; see \cite[Thm. 5.7]{GSAS21}.
\begin{algorithm}[htbp]
	\caption{RGD algorithm for the optimization problem~\eqref{eq:optim_prob}}
	\label{alg:RGD}
	\begin{algorithmic}[1]
		\REQUIRE The cost function $f$, 
		initial guess $X_{(0)}\in\iSt_{A,J}(k,n)$, $\gamma_0>0$,
		\mbox{$0<\gamma_{\min}<\gamma_{\max}$}, 
		$\beta, \delta\in(0,1)$, $\alpha \in [0,1]$, 
		$q_0=1$, $c_0 = f(X_{(0)})$. 
		\ENSURE Sequence of iterates  $\{X_{(j)}\}$. 
		\FOR{$j=0,1,2,\dots$}
		\STATE Compute $Z_{(j)} = -\gradm f(X_{(j)})$. 
		\IF{$j>0$} 
		\STATE{ 
			$
			\gamma_j=\left\{\begin{array}{ll}
				\dfrac{\langle W_{(j-1)},W_{(j-1)}\rangle}{\abs{\tr\left(W_{(j-1)}^T Y_{(j-1)}^{}\right)}} 
				&\text{for odd } j, \\[5mm]
				\dfrac{\abs{\tr\left(W_{(j-1)}^T Y_{(j-1)}^{}\right)}}{\langle Y_{(j-1)},Y_{(j-1)}\rangle}
				&\text{for even } j,
			\end{array}\right.
			$\\
			where $W_{(j-1)} = X_{(j)} - X_{(j-1)}$ and $Y_{(j-1)} =Z_{(j)}-Z_{(j-1)}$.
		}
		\ENDIF
		\STATE Calculate the trial step size $\gamma_j=\max\bigl(\gamma_{\min},\min(\gamma_j,\gamma_{\max})\bigr)$.			
		\STATE Find the smallest integer $\ell$  such that the 
		nonmonotone condition 
		\begin{equation*}
			f\big(\RZi(\tau_j Z_{(j)})\big) \le c_j  + \beta\, \tau_j\, \gM\big(\gradm f(X_{(j)}), Z_{(j)}\big)
		\end{equation*} holds and $\RZi(\tau_j Z_{(j)})$ is well-defined, where $\tau_j=\gamma_j\, \delta^{\ell}$. 
		\STATE Set $X_{(j+1)} = \RZi(\tau_j Z_{(j)})$.
		\STATE Update $q_{j+1} = \alpha q_{j} + 1$ and
		$\displaystyle{c_{j+1} = \frac{\alpha q_{j}}{q_{j+1}} c_{j}  + \frac{1}{q_{j+1}} f(X_{(j+1)})}$.
		\ENDFOR
	\end{algorithmic}
\end{algorithm}

\subsection{Riemannian conjugate gradient method}\label{subsect:RCG_Alg}
Meanwhile, the RCG algorithm is a bit more involved. Here, we adopt the recent general framework \cite[Alg. 4.1]{Sato22} for Riemannian manifold to the indefinite Stiefel manifold using the vector transport and inverse retraction derived in section~\ref{sec:VecTrans}. For completeness, we recall it here in Algorithm~\ref{alg:RCG}.
\begin{algorithm}[t]
	\caption{RCG algorithm for the optimization problem~\eqref{eq:optim_prob}}
	\label{alg:RCG}
	\begin{algorithmic}[1]
		\REQUIRE The cost function $f$,
		initial guess $X_{(0)}\in\iSt_{A,J}(k,n)$. 
		\ENSURE Sequence of iterates $\{X_{(j)}\}$. 
		\STATE Compute $Z_{(0)} = -\gradm f(X_{(0)})$. 
		\FOR{$j=0,1,2,\dots$}
		\STATE Compute step size $\gamma_j$ and $X_{(j+1)} = \RZi(\gamma_jZ_{(j)})$.
		\STATE Compute $G_{(j+1)} = \gradm f(X_{(j+1)})$ and $\beta_{j+1}$. 
		\STATE Compute the search direction $Z_{(j+1)} = -G_{(j+1)} + \beta_{(j+1)}s_j\mathscr{T}^{(j)}(Z_{(j)})$.
		\ENDFOR
	\end{algorithmic}
\end{algorithm}
Using a retraction step as in \eqref{eq:RGD_update}, the key difference is that the search direction is updated as a linear combination of the present negative gradient and the search direction from the previous step. Specifically, 
\begin{equation*}
	Z_{{0}} = -\grad(X_{(0)}),\quad Z_{(j+1)} = -\grad(X_{(j+1)})+ \beta_{j+1}s_{j}\mathscr{T}^{(j)}(Z_{(j)}), j=0,1,2,\ldots
\end{equation*}
in which $\beta_{j+1}$ is a method parameter, $s_{j}$ is a scaling parameter that verifies
\begin{equation*}
	0 < s_{j} \leq \min\left\{1,\frac{\|Z_{(j)}\|_{X_{(j)}}}{\|\mathscr{T}^{(j)}(Z_{(j)})\|_{X_{(j+1)}}}\right\},
\end{equation*}
where $\|\cdot\|_X$ stands for the norm associated with the Riemannian metric $\langle \cdot,\cdot\rangle_X$ on the tangent space at $X$, to ensure the Ring-Wirth condition \cite{RingW12}, and $\mathscr{T}^{(j)}$ is a mapping transporting $Z_{(j)}$---the search direction being tangent at $X_{(j)}$---to the tangent space at $X_{(j+1)}$. With the tools prepared for $\mathscr{T}^{(j)}(Z_{(j)})$, we can either use the vector transport as the differentiated retraction $\T^{\mathrm{dqr}}_{\tau_jZ_{(j)}}[Z_{(j)}]$ or the inverse mapping $-\dfrac{1}{\tau_{j}}(\RX_{X_{(j+1)}}^{\mathrm{qr}})^{-1}(X_{(j)})$. 

We now discuss computation of the coefficient $\beta$ in RCG algorithm~\ref{alg:RCG}. Various formulae were analyzed in \cite[sect. 4.3]{Sato22} three of which are invoked in our tests:
\begin{description}
	\item[Fletcher-Reeves (FR):] $\beta_{j+1} = \dfrac{\|G_{(j+1)}\|^2_{X_{(j+1)}}}{\|G_{(j)}\|^2_{X_{(j)}}}$,
	\item[Dai-Yuan (DY):] $\beta_{j+1} = \dfrac{\|G_{(j+1)}\|^2_{X_{(j+1)}}}{\langle G_{(j+1)}, s_j\mathscr{T}^{(j)}(Z_{(j)})\rangle_{X_{(j+1)}} - \langle G_{(j)},Z_{(j)}\rangle_{X_{(j)}}}$,
	\item[Conjugate descent (CD):]  $\beta_{j+1} = \dfrac{\|G_{(j+1)}\|^2_{X_{(j+1)}}}{-\langle G_{(j)},Z_{(j)}\rangle_{X_{(j)}}}$.
\end{description}

In the numerical examples presented in section~\ref{sec:numer}, we also compare the behavior of the RCG method using different vector transports, including the ones obtained by orthogonal projections \cite[subsect. 8.1.3]{AbsiMS08}. 
For the reader's convenience, we present their formulae. 
Let $U,V$ be vectors in the tangent space $T_X\iSt_{A,J}(k,n),$ $\RX$ a retraction on $\iSt_{A,J}(k,n),$ and $\Mx \in\SPD(n)$ depend smoothly on $X\in\iSt_{A,J}(k,n).$ For each $X\in\iSt_{A,J}(k,n),$ the orthogonal projection $\PX^{\Mx}$ from $\Rbnk$ onto $T_X\iSt_{A,J}(k,n)$ with respect to the tractable metric $\gM$ on $\iSt_{A,J}(k,n)$ is defined by $\PX^{\Mx}(Y) = Y - \Mxa AXW_{X,Y},$ $Y\in\Rbnk,$ where $W_{X,Y}$ is the solution to the Lyapunov equation 
\begin{equation*}
	(X^{T}A\Mxa A X)W+W(X^{T}A\Mxa A X) = 2\;\sym(X^{T}AY),
\end{equation*}
with unknown $W\in\Rbkk$ and $\sym(\cdot)$ means the symmetric part of called matrix \cite[Prop. 3.2]{TiepSon2026}. Then, the vector transport defined by this orthogonal projection is given by 
\begin{equation}\label{vtran_prM}
	\T^{\mathcal{P},\RX}_U(V)\coloneq \mathcal{P}_{\RZ(U)}^{\mathbf{M}_{\RZ(U)}}(V)=V-\mathbf{M}_{\RZ(U)}^{-1}A\RZ(U)W_{\RZ(U),V}.
\end{equation}
Specifically, when $\Mx=I_n,$ which corresponds to the Euclidean metric, the vector transport \eqref{vtran_prM} becomes
\begin{equation*}
	\T^{\mathcal{P}^{\mathrm{e}},\RX}_U(V) = V - A \RZ(U) W_{\RZ(U),V},
\end{equation*}
where $W_{\RZ(U),V}$ is the unique solution to the Lyapunov equation of unknown $W$
$$\RZ(U)^{T}A^2 \RZ(U)W+W\RZ(U)^{T}A^2 \RZ(U)= 2\;\sym\left(\RZ(U)^{T}AV\right).$$
Likewise, in the case of generalized canonical metric, in view of \cite[Sect. 3]{TiepAOS2026}, one can directly see that the associated orthogonal projection based vector transport is formulated as 
\begin{equation*}
	\T^{\mathcal{P}^{\mathrm{c}},\RX}_U(V) = V - \RZ(U)J\sym\left(\RZ(U)^TAV\right).
\end{equation*}

Convergence of the RCG algorithm as above was intensively analyzed in \cite[sect. 6]{Sato22}. We only mention here that the step size $\gamma_j$ in Algorithm~\ref{alg:RCG} is implemented following Armijo's rule.

\section{Numerical examples}\label{sec:numer}
To illustrate the derived theoretical results and see the numerical behavior of the optimization schemes previously described, in this section we present several examples. First, we will run the RGD Algorithm~\ref{alg:RGD}, in which the iQR retraction is used, whose outcome is compared to that of the schemes using the Cayley retraction \cite{TiepSon2026} and the quasi-geodesic retraction \cite{TiepAOS2026}. After that, the differentiated and the inverse iQR retraction as means for transporting tangent vectors are numerically verified in RCG schemes. Specifically, we compare the numerical behavior of the RCG method with that of RGD method in similar settings, and with the ready-to-use RCG schemed using orthogonal projection for vector transport.

The numerical experiments are performed on a laptop with Intel(R) Core(TM) i7-1185G7 (at 3.0 GHz, 128 MB Cache,  16GB RAM) running MATLAB R2018a under Windows 11 Pro. 

\subsection{Riemannian gradient descent method} 
We set the parameters in Algorithm~\ref{alg:RGD} as follows. 
In backtracking search, we set $\beta = 1\e{-4}$, $\delta = 5\e{-1}$, $\gamma_0 = 1\e{-3}$, 
$\gamma_{\min} = 1\e{-10}$, $\gamma_{\max} =1\e{+5}$.  Moreover, $\alpha = 0.85$ is used in the 
nonmonotone condition and while $iter$ and $\rho$ in Algorithm~\ref{alg:iQR_retr_GS} are set to $10$ and $0.5$, respectively. 
The stopping tolerance $\texttt{rstop}$ indicates a convergence at $X_*$ when $\|\gradm f(X_*)\|_{X_*}\leq\texttt{rstop}\|\gradm f(X_{(0)})\|_{X_{(0)}}$. 

We consider trace minimization problem of which the cost function is given by
$f(X) = \tr\left(X^TMX\right)$ where $M\in \SPD(n)$ and $X$ is subject to $X^TAX = J$ where $A\in \symset(n)$ is nonsingular with  $\irm_+(A)=p, \irm_-(A) = m$, and $p+m = n$, $J = \diag(I_{k_p},-I_{k_m})$ and $k_p+k_m = k, k_p\leq p, k_m \leq m$. A global solution to this problem allows us to determine the smallest $k$ eigenvalues of positive-definite matrix pencils and the associated eigenvectors; see \cite{KovaV95} and \cite[subsect. 6.1]{TiepSon2026} for more details. In each test, we present the value of the objective function (obj.), the norm in the chosen metric of the Riemannian gradient (grad.), the relative error in computing the mentioned eigenvalues (eig. rel. err.) 
$\|MV - AVD\|_F/\|AVD\|_F$ where
$V$ is a matrix of (generalized) eigenvectors associated with the computed eigenvalues 
listed in the diagonal matrix $D$, the feasibility (feas.) $\|X_*^TAX_*-J\|_F$, the number of iterations ($\#$iter.), the number of function evaluations ($\#$eval.), and the CPU time (CPU) needed to obtain $X_*$. 

The data for the first test are generated as follows. With $m=p=1000$, matrix $A = \diag(1,\ldots,p, -1,$ $-2,\ldots,-m)$, $M = \left[\begin{smallmatrix}
	M_1&0\\0&M_2
\end{smallmatrix}\right]$, where $M_1 \in \R^{p\times p}$ and $M_2\in \R^{m\times m}$ are  randomly seeded in MATLAB by numbers 1 and 2, respectively, with generator \texttt{twister} and then orthogonalized using \texttt{orth}. The initial guess $X_{(0)}$ is chosen as $\diag(1/\sqrt{1},\ldots,1/\sqrt{k_p}, 1/\sqrt{1},$ $\ldots,1/\sqrt{k_m})$ where $k_p = 12, k_m = 8$. The iteration is terminated when either the stopping tolerance $1\e{-9}$ is reached or the number of iteration exceeds the allowed maximum $\texttt{itermax} = 10000$. In Table~\ref{tab:tracemin_2000}, we report a numerical comparison between the four retractions: iQR factorization based (iQR), the polar decomposition based \cite[form. (47)]{PengGao2026} (pol) the economical formulation of Cayley \cite[form. (29)]{TiepSon2026} (Cay), and the one based on quasi-geodesic \cite[form. (41)]{TiepAOS2026} (qgeo) in the three metrics: Euclidean (Euclid.), weighted Euclidean (wEuclid.), and the generalized canonical (canon.). In the case of weighted Euclidean metric, as matrix $M$ in the cost function is spd, it is taken as the one defining the metric. It is easily see that using iQR retraction, as expected, significantly improves the feasibility of the derived solution. Moreover, like the polar decomposition based retraction, it needs less iterations and  hence less CPU time.

\begin{table}[h!]
	\centering
	\caption{RGD method for the trace minimization problem for positive-definite matrix pencils $(M,A)$ with $n=2000$, $p = m = 1000$, $M = \left[\begin{smallmatrix}
			M_1&0\\0&M_2
		\end{smallmatrix}\right]$, where $M_1 \in \SPD(p)$ and $M_2\in \SPD(m)$, $A =\diag(1,\ldots,p,-m,\ldots,-1)$,  $\emph{\texttt{rstop}} = 1\e-9$.\label{tab:tracemin_2000}}
	\footnotesize
	\begin{tabular}{c l c c c c r r r}
		\toprule
		Metr.& retr.& obj. & grad. & eig. rel. err. & feas. & $\#$iter. & $\#$eval. & CPU \\
		\midrule 
		&Cay& $2.834\e-4$ &$3.718\e-5$& $7.935\e-3$ & $3\e-12$& 6020& 10995 & 28.4 \\
		& pol & $2.834\e-4$ & $3.658\e-5$& $7.795\e-5$ & $7\e-12 $ & 4912 & 9056 & 23.1\\
		canon.&qgeo&$2.834\e-4$& $3.597\e-5$& $7.667\e-3$& $8\e-13$& 5805& 10763& 34.5\\
		&iQR&$2.834\e-4$ &$3.534\e-5$& $7.531\e-3$& $1\e-15$& 4401 & 8117& 19.4\\
		\midrule 
		& Cay & $2.836\e-4$ &$3.770\e-5$ &$8.027\e-3$ &$1\e-11$& 10000& 20672& 52.2 \\
		& pol & $2.834\e-4$ &$3.594\e-5$ &$7.676\e-3$ &$2\e-11$& 6277& 12882& 33.0 \\
		Euclid.& qgeo& $2.834\e-4$ & $3.498\e-5$ & $7.483\e-3$ & $1\e-11$ & 9692 & 19801 & 60.2 \\
		& iQR& $2.834\e-4$& $3.678\e-5$ &$7.851\e-3$&$1\e-15$ & 6240& 12744& 50.1 \\
		\midrule 
		&Cay& $2.832\e-4$ & $5.811\e-8$ & $7.673\e-4$ & $2\e-10$& 54& 55 &2.8 \\
		&pol& $2.832\e-4$ & $7.964\e-8$ & $8.982\e-4$ & $1\e-10$& 39 & 40 &2.2 \\
		wEuclid. & qgeo & $2.832\e-4$ & $5.865\e-9$ & $4.328\e-4$& $1\e-10$& 67 & 68 & 3.6 \\
		& iQR & $2.832\e-4$& $1.348\e-8$ & $8.931\e-5$ & $2\e-15$ & 46& 47& 2.5 \\
		\bottomrule
	\end{tabular}
\end{table}

In the second trace minimization model, we consider an LREVP in which, one encounters the positive-definite matrix pencil of the form 
$$M - \lambda A :=\begin{bmatrix}
	M_1&0\\0 & M_2
\end{bmatrix} - \lambda \begin{bmatrix}
	0&I_p\\I_p & 0
\end{bmatrix}.$$
The data, also used in \cite{KresPS2014,BaiL13}, for our test are derived from an electronic structure calculation project in which the matrices $M_1$ and $M_2$ are both of size 5660 and several positive smallest eigenvalues need to be computed. Here, we will run the test under the geometry of weighted Euclidean metric represented by the matrix $M$. Three retractions are used with $\texttt{rstop} = 1\e-8$ in order to reconstruct the smallest four reference eigenvalues
\begin{align*}
	&\lambda^+_1 \approx 0.541812517132466,\quad \lambda^+_2 \approx 0.541812517132473,\\
	&\lambda^+_3 \approx 0.541812517132498,\quad \lambda^+_4 \approx 0.615143209274579.
\end{align*}
\begin{table}[htb]
	\centering
	\caption{RGD method for the LREVP via trace minimization with real-world data from an electronic structure calculation project: $n = 11320, p = 5660$, $M = \left[\begin{smallmatrix}
			M_1&0\\0&M_2
		\end{smallmatrix}\right]$, where $M_1, M_2 \in \SPD(p)$  $A =\left[\begin{smallmatrix}
			0&I_p\\I_p&0
		\end{smallmatrix}\right]$,  $\emph{\texttt{rstop}} = 1\e-8$.\label{tab:tracemin_KM}}
	\footnotesize
	\begin{tabular}{l c c c c r r r}
		\toprule
		Retr. & grad. & eig. $\ell^1$ err. & feas. & $\#$iter. & $\#$eval. & CPU \\ \midrule 
		Cay & $3.262\e-8$ & $7.189\e-10$ &$3\e-09$& 130& 131& 663.5 \\
		pol & $3.135\e-8$ & $7.471\e-10$  &$3\e-09$& 132& 133& 625.2 \\
		qgeo&  $2.111\e-8$ & $6.153\e-10$ & $1\e-09$ & 122 & 124 & 612.4 \\
		iQR& $1.847\e-8$ & $1.763\e-13$ &$3\e-16$ & 115& 116& 597.3 \\
		
		\bottomrule
	\end{tabular}
\end{table}
\begin{figure}[h]
	\centering
	\includegraphics[width=0.85\textwidth]{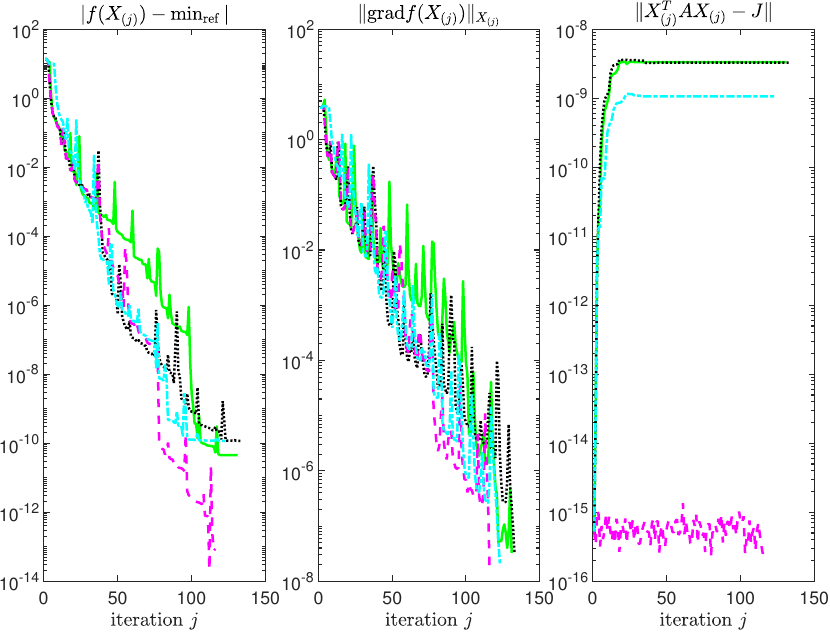}
	\caption{Convergence history of the RGD method for the LREVP problem using different retractions: generalized canonical (\mlegend{green}), polar decomposition based (\mlegend{black,dotted}), iQR  (\mlegend{magenta,dashed}), and quasi-geodesic (\mlegend{cyan,dash dot})\label{fig:trace_KM}.}
\end{figure}
This requires the matrix $J = I_4$. With the initial guess $X_{(0)} = \left[\begin{smallmatrix}
	Y\\Y
\end{smallmatrix}\right]/\sqrt{2}$ of which $Y\in \R^{p\times k}$ is first randomly generated in MATLAB by $\texttt{rng}(5,\texttt{'twister'})$ and then orthogonalized, the result is shown in Table~\ref{tab:tracemin_KM} in which the third column represents the error of four computed eigenvalues $d_1,\ldots,d_4$ in $\ell^1$-norm: $\sum_{j=1}^4|d_j - \lambda_j^+|$.  Figure~\ref{fig:trace_KM} reveals the convergence history where in the left figure, $\min_{\mathrm{ref}} := \sum_{j=1}^4\lambda_j^+$.  One can see that all three schemes converge in which the one employing the iQR retraction delivers the best result with fewer iterations, less time consumed. Especially, although the norm of the gradient at convergence is apparently of the same level as the others, the feasibility violation along the iteration is much smaller than the others and most probably, this fact results in more accurate eigenvalues
\begin{align*}
	0.541812517132432,\ 
	0.541812517132434,\ 
	0.541812517132440,\ 
	0.615143209274624
\end{align*}
whose $\ell^1$ error, as shown in the third column of Table~\ref{tab:tracemin_KM}, is of three order smaller than that of the schemes using the Cayley and quasi-geodesic retractions. This accuracy is apparently approaching that of the numerical method LOBPCG especially designed for the generalized eigenvalue problem of positive-definite pencils \cite[Fig. 1]{KresPS2014}.

\subsection{Riemannian conjugate gradient method}
Our purpose in this subsection is to numerically verify the two mappings derived from the iQR retraction by differentiating and inverting as a component in RCG algorithm. Namely, we will present numerical behavior of the RCG schemes using the two vector mappings evolved from the iQR retraction and compare with the ones employing the orthogonal projection associated with the metric. To focus on the iQR factorization topic, we will use in this section the iQR retraction only, although one may choose another. 

\begin{figure}[h]
	\centering
	\includegraphics[width=0.8\textwidth]{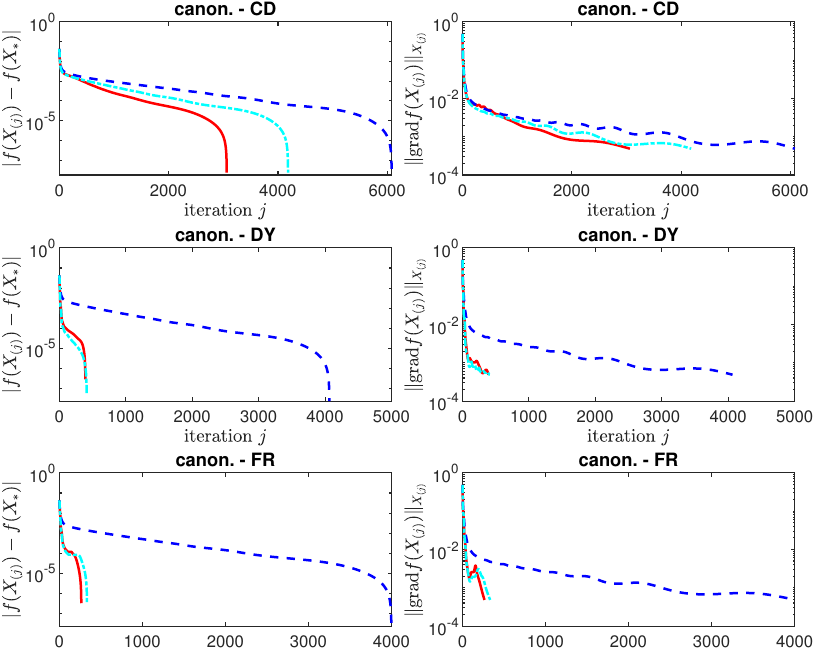}
	\includegraphics[width=0.8\textwidth]{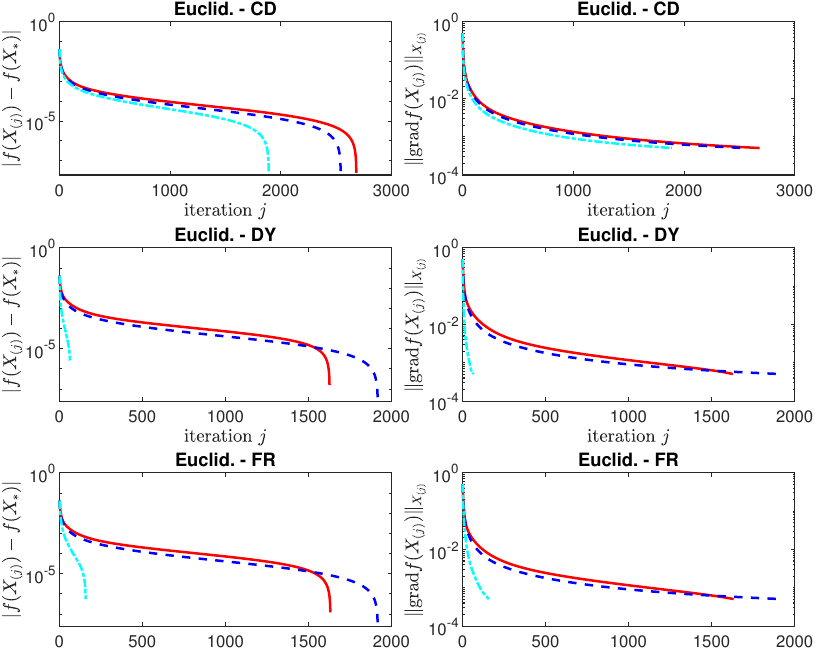}
	\caption{RCG schemes for the trace quotient cost function using generalized canonical (canon.) and Euclidean (Euclid.) metrics, $\beta$-coefficients DY, CD, and FR, and differentiated (\mlegend{red}), inverse iQR retraction (\mlegend{blue,dashed}), and orthogonal projection (\mlegend{cyan,dash dot}) \label{fig:tracequo}.}
\end{figure}

For a cost function, we consider a synthetic trace ratio  $\tr(X^TMX)/\tr(X^TNX)$ with $n=500$, $M$ and $N$ are $n\times n$ Lehmer and Kac-Murdock-Szego Toeplitz matrix of parameter value $\rho = 0.5$, which are both spd, $X^TAX = J$ where $A = \diag(1,\ldots,p,-1,\ldots,-m)$ of which $p = 300, m= 200$, and $J = \diag(1,2,3,-1,-2)$. The initial iterate $X_{(0)}$ is set as $\left[\begin{smallmatrix}U&0\\0&V\end{smallmatrix}\right]$ where $U\in\R^{p\times 3}$ and $V\in\R^{m\times 2}$ are first generated using generator $\texttt{v5uniform}$ with seed 1 and 2, orthogonalized, and then left multiplied by $\diag(1/\sqrt{1},\ldots,1/\sqrt{p})$ and $\diag(1/\sqrt{1},\ldots,1/\sqrt{m})$, respectively. Table~\ref{tab:tracequotient} briefly reports the numerical results where the second column ``$\beta$'' lists the chosen strategies to compute the coefficient $\beta_{j+1}$ in Algorithm~\ref{alg:RCG}; the third column consists of the vector transport mappings used: differentiated retraction (diff.), inverse retraction (invretr.), and the orthogonal projection (proj.). The parameters for the Armijo backtracking procedure are set the same as in RGD algorithm; the initial step length $\gamma = 0.1$. Figure~\ref{fig:tracequo} reveals the numerical behaviors of the schemes presented. It is observed that with this setting, all schemes are convergent and deliver the same optimal value of which, the ones employing the differentiated iQR retraction and the orthogonal projection are faster in reaching a solution.
\begin{table}[h!]
	\centering
	\caption{RCG method for the trace quotient problem $\tr(X^TMX)/\tr(X^TNX)$ with $n=500$, $M$ and $N$ are $n\times n$ Lehmer and Kac-Murdock-Szego Toeplitz matrix of $\rho = 0.5$ which are both spd and $X^TAX = J$ where $A = \diag(1,\ldots,p,-1,\ldots,-m)$ of which $p = 300, m= 200$ and $J = \diag(1,2,3,-1,-2)$.\label{tab:tracequotient}}
	\footnotesize
	\begin{tabular}{c l c c c c r r r}
		\toprule
		Metr.& $\beta$ & vtrans& obj. & grad. & feas. & $\#$iter. & CPU \\ \midrule
		& & diff. & $0.0112$ &$4.868\e-4$  &$1.3\e-14$& 3063& 1.94 \\
		& CD & invretr.& $0.0112$ & $4.866\e-4$  & $3.6\e-15$ & 6081 &  4.00 \\
		& & proj.& $0.0112$& $4.866\e-4$ &$5.6\e-15$ & 4185 & 2.18 \\
		\cmidrule{2-8}
		& & diff. & $0.0112$ &$4.867\e-4$ &$8.0\e-15$& 392& 0.35 \\
		canon	& DY & invretr.& $0.0112$ & $4.866\e-4$ &  $1.8\e-15$ & 4063 &  2.69 \\
		& & proj.& $0.0112$ & $4.867\e-4$ & $1\e-14$ & 411& 0.25 \\
		\cmidrule{2-8}
		& & diff. & $0.0112$ &$4.804\e-4$  &$1.5\e-14$& 265& 0.18 \\
		& FR & invretr.& $0.0112$& $4.866\e-4$  & $8.9\e-15$ & 3997 &  2.44 \\
		& & proj.& $0.0112$ & $4.818\e-4$ & $2.9\e-14$ & 333 & 0.22 \\
		\midrule
		& & diff. & $0.0113$ &$5.068\e-4$  &$7.2\e-16$& 2682& 1.36 \\
		& CD & invretr.& $0.0112$ & $5.069\e-4$  & $4.0\e-15$ & 2541 &  1.19 \\
		& & proj.& $0.0112$ & $5.068\e-4$ & $2.9\e-15$ & 1891& 0.97 \\
		\cmidrule{2-8}
		& & diff. & $0.0112$ &$5.057\e-4$ &$4.5\e-15$& 1627& 0.87 \\
		Euclid	& DY & invretr.& $0.0112$ & $5.069\e-4$ & $1.9\e-15$ & 1917 &  1.05 \\
		& & proj.& $0.0112$ & $5.067\e-4$ & $5.6\e-15$ & 65& 0.04 \\
		\cmidrule{2-8}
		& & diff. & $0.0113$ &$5.063\e-4$ &$7.2\e-15$& 1632 & 0.82 \\
		& FR & invretr.& $0.0112$ & $5.070\e-4$ & $1.2\e-14$ & 1917 &  0.91 \\
		& & proj.& $0.0112$ & $5.056\e-4$ & $4.8\e-15$ & 159& 0.08 \\
		\bottomrule
	\end{tabular}
\end{table}

\section{Conclusion}
Via revisiting the indefinite QR matrix factorization, we constructed a new retraction on the indefinite Stiefel manifold. When applied to Riemannian optimization methods, it is superior to the existing ones in maintaining the feasibility and delivering more accurate results. We also computed the two mappings that transport vectors between different tangent spaces by differentiating and inverting the new retraction, which allow new Riemannian conjugate gradient schemes.

A comprehensive survey and numerical comparison of Riemannian conjugate gradient methods on the indefinite Stiefel manifold are beyond the scope of the present work. A systematic investigation of these methods, as well as the possible development of more efficient conjugate gradient schemes, is left for future work.

\backmatter

\bmhead{Acknowledgements}
This research was funded by the Vietnam National Foundation for Science and Technology Development (NAFOSTED) under the grant number 101.01-2025.25.

\section*{Declarations}

\bmhead{Conflict of interest} The authors declare that they have no conflict of interest.

\bmhead{Data availability} The procedures for generating synthetic data are described in detail in the paper. The data for the LREVP model are available from the authors upon request.

\bmhead{Code availability} The code for reproducing the numerical results presented in this paper is available at \href{https://sites.google.com/view/ntson/code}{https://sites.google.com/view/ntson/code}.






\begin{thebibliography}{30}
	\ifx \bisbn   \undefined \def \bisbn  #1{ISBN #1}\fi
	\ifx \binits  \undefined \def \binits#1{#1}\fi
	\ifx \bauthor  \undefined \def \bauthor#1{#1}\fi
	\ifx \batitle  \undefined \def \batitle#1{#1}\fi
	\ifx \bjtitle  \undefined \def \bjtitle#1{#1}\fi
	\ifx \bvolume  \undefined \def \bvolume#1{\textbf{#1}}\fi
	\ifx \byear  \undefined \def \byear#1{#1}\fi
	\ifx \bissue  \undefined \def \bissue#1{#1}\fi
	\ifx \bfpage  \undefined \def \bfpage#1{#1}\fi
	\ifx \blpage  \undefined \def \blpage #1{#1}\fi
	\ifx \burl  \undefined \def \burl#1{\textsf{#1}}\fi
	\ifx \doiurl  \undefined \def \doiurl#1{\url{https://doi.org/#1}}\fi
	\ifx \betal  \undefined \def \betal{\textit{et al.}}\fi
	\ifx \binstitute  \undefined \def \binstitute#1{#1}\fi
	\ifx \binstitutionaled  \undefined \def \binstitutionaled#1{#1}\fi
	\ifx \bctitle  \undefined \def \bctitle#1{#1}\fi
	\ifx \beditor  \undefined \def \beditor#1{#1}\fi
	\ifx \bpublisher  \undefined \def \bpublisher#1{#1}\fi
	\ifx \bbtitle  \undefined \def \bbtitle#1{#1}\fi
	\ifx \bedition  \undefined \def \bedition#1{#1}\fi
	\ifx \bseriesno  \undefined \def \bseriesno#1{#1}\fi
	\ifx \blocation  \undefined \def \blocation#1{#1}\fi
	\ifx \bsertitle  \undefined \def \bsertitle#1{#1}\fi
	\ifx \bsnm \undefined \def \bsnm#1{#1}\fi
	\ifx \bsuffix \undefined \def \bsuffix#1{#1}\fi
	\ifx \bparticle \undefined \def \bparticle#1{#1}\fi
	\ifx \barticle \undefined \def \barticle#1{#1}\fi
	\bibcommenthead
	\ifx \bconfdate \undefined \def \bconfdate #1{#1}\fi
	\ifx \botherref \undefined \def \botherref #1{#1}\fi
	\ifx \url \undefined \def \url#1{\textsf{#1}}\fi
	\ifx \bchapter \undefined \def \bchapter#1{#1}\fi
	\ifx \bbook \undefined \def \bbook#1{#1}\fi
	\ifx \bcomment \undefined \def \bcomment#1{#1}\fi
	\ifx \oauthor \undefined \def \oauthor#1{#1}\fi
	\ifx \citeauthoryear \undefined \def \citeauthoryear#1{#1}\fi
	\ifx \endbibitem  \undefined \def \endbibitem {}\fi
	\ifx \bconflocation  \undefined \def \bconflocation#1{#1}\fi
	\ifx \arxivurl  \undefined \def \arxivurl#1{\textsf{#1}}\fi
	\csname PreBibitemsHook\endcsname
	
	\bibitem[\protect\citeauthoryear{Tiep and Son}{2026}]{TiepSon2026}
	\begin{barticle}
		\bauthor{\bsnm{Tiep}, \binits{D.V.}},
		\bauthor{\bsnm{Son}, \binits{N.T.}}:
		\batitle{A {R}iemannian gradient descent method for optimization on the
			indefinite {S}tiefel manifold}.
		\bjtitle{Numer. Linear Algebra Appl.}
		\bvolume{33}(\bissue{2}),
		\bfpage{e70077}
		(\byear{2026})
		\doiurl{10.1002/nla.70077}
	\end{barticle}
	\endbibitem
	
	\bibitem[\protect\citeauthoryear{Kova\v{c}-Striko and
		Veseli\'{c}}{1995}]{KovaV95}
	\begin{barticle}
		\bauthor{\bsnm{Kova\v{c}-Striko}, \binits{J.}},
		\bauthor{\bsnm{Veseli\'{c}}, \binits{K.}}:
		\batitle{Trace minimization and definiteness of symmetric pencils}.
		\bjtitle{Linear Algebra Appl.}
		\bvolume{216},
		\bfpage{139}--\blpage{158}
		(\byear{1995})
		\doiurl{10.1016/0024-3795(93)00126-K}
	\end{barticle}
	\endbibitem
	
	\bibitem[\protect\citeauthoryear{Bai and Li}{2012}]{BaiL12}
	\begin{barticle}
		\bauthor{\bsnm{Bai}, \binits{Z.}},
		\bauthor{\bsnm{Li}, \binits{R.-C.}}:
		\batitle{Minimization principles for the linear response eigenvalue problem
			{I}: Theory}.
		\bjtitle{SIAM J. Matrix Anal. Appl.}
		\bvolume{33}(\bissue{4}),
		\bfpage{1075}--\blpage{1100}
		(\byear{2012})
		\doiurl{10.1137/110838960}
	\end{barticle}
	\endbibitem
	
	\bibitem[\protect\citeauthoryear{Bai and Li}{2014}]{BaiL14}
	\begin{barticle}
		\bauthor{\bsnm{Bai}, \binits{Z.}},
		\bauthor{\bsnm{Li}, \binits{R.-C.}}:
		\batitle{Minimization principles and computation for the generalized linear
			response eigenvalue problem}.
		\bjtitle{BIT}
		\bvolume{54},
		\bfpage{31}--\blpage{54}
		(\byear{2014})
		\doiurl{10.1007/s10543-014-0472-6}
	\end{barticle}
	\endbibitem
	
	\bibitem[\protect\citeauthoryear{Slapni\v{c}ar and Truhar}{2000}]{SlapT2000}
	\begin{barticle}
		\bauthor{\bsnm{Slapni\v{c}ar}, \binits{I.}},
		\bauthor{\bsnm{Truhar}, \binits{N.}}:
		\batitle{Relative perturbation theory for hyperbolic eigenvalue problem}.
		\bjtitle{Linear Algebra Appl.}
		\bvolume{309}(\bissue{1-3}),
		\bfpage{57}--\blpage{72}
		(\byear{2000})
		\doiurl{10.1016/S0024-3795(99)00126-3}
	\end{barticle}
	\endbibitem
	
	\bibitem[\protect\citeauthoryear{Tabaghi et~al.}{2024}]{TabaKWM2024}
	\begin{barticle}
		\bauthor{\bsnm{Tabaghi}, \binits{P.}},
		\bauthor{\bsnm{Khanzadeh}, \binits{M.}},
		\bauthor{\bsnm{Wang}, \binits{Y.}},
		\bauthor{\bsnm{Mirarab}, \binits{S.}}:
		\batitle{Principal component analysis in space forms}.
		\bjtitle{IEEE Trans. Signal Process.}
		\bvolume{72},
		\bfpage{4428}--\blpage{4443}
		(\byear{2024})
		\doiurl{10.1109/TSP.2024.3457529}
	\end{barticle}
	\endbibitem
	
	\bibitem[\protect\citeauthoryear{Onn et~al.}{1989}]{OnnSB1989}
	\begin{bchapter}
		\bauthor{\bsnm{Onn}, \binits{R.}},
		\bauthor{\bsnm{Steinhardt}, \binits{A.O.}},
		\bauthor{\bsnm{Bojanczyk}, \binits{A.}}:
		\bctitle{The hyperbolic singular value decomposition and applications}.
		In: \bbtitle{Proceedings of the 32nd Midwest Symposium on Circuits and
			Systems},
		vol. \bseriesno{1},
		pp. \bfpage{575}--\blpage{577}
		(\byear{1989}).
		\doiurl{10.1109/MWSCAS.1989.101919}
	\end{bchapter}
	\endbibitem
	
	\bibitem[\protect\citeauthoryear{Nocedal and Wright}{2006}]{NoceW06}
	\begin{bbook}
		\bauthor{\bsnm{Nocedal}, \binits{J.}},
		\bauthor{\bsnm{Wright}, \binits{S.J.}}:
		\bbtitle{Numerical Optimization},
		\bedition{2}nd edn.
		\bpublisher{Springer},
		\blocation{New York}
		(\byear{2006}).
		\doiurl{10.1007/978-0-387-40065-5}
	\end{bbook}
	\endbibitem
	
	\bibitem[\protect\citeauthoryear{Sun and Yuan}{2006}]{SunYuan2026}
	\begin{bbook}
		\bauthor{\bsnm{Sun}, \binits{W.}},
		\bauthor{\bsnm{Yuan}, \binits{Y.-X.}}:
		\bbtitle{Optimization Theory and Methods: Nonlinear Programming}.
		\bpublisher{Springer},
		\blocation{New York, NY}
		(\byear{2006}).
		\doiurl{10.1007/b106451}
	\end{bbook}
	\endbibitem
	
	\bibitem[\protect\citeauthoryear{Absil et~al.}{2008}]{AbsiMS08}
	\begin{bbook}
		\bauthor{\bsnm{Absil}, \binits{P.-A.}},
		\bauthor{\bsnm{Mahony}, \binits{R.}},
		\bauthor{\bsnm{Sepulchre}, \binits{R.}}:
		\bbtitle{Optimization Algorithms on Matrix Manifolds}.
		\bpublisher{Princeton University Press},
		\blocation{Princeton, NJ}
		(\byear{2008})
	\end{bbook}
	\endbibitem
	
	\bibitem[\protect\citeauthoryear{Boumal}{2023}]{Boumal23}
	\begin{bbook}
		\bauthor{\bsnm{Boumal}, \binits{N.}}:
		\bbtitle{An Introduction to Optimization on Smooth Manifolds}.
		\bpublisher{Cambridge University Press}, \blocation{Cambridge}
		(\byear{2023}).
		\doiurl{10.1017/9781009166164}
	\end{bbook}
	\endbibitem
	
	\bibitem[\protect\citeauthoryear{Tiep et~al.}{2026}]{TiepAOS2026}
	\begin{barticle}
		\bauthor{\bsnm{Tiep}, \binits{D.V.}},
		\bauthor{\bsnm{An}, \binits{D.T.V.}},
		\bauthor{\bsnm{Oanh}, \binits{N.T.N.}},
		\bauthor{\bsnm{Son}, \binits{N.T.}}:
		\batitle{A generalized canonical metric for optimization on the indefinite
			{S}tiefel manifold}.
		\bjtitle{J. Optim. Theory Appl.}
		\bvolume{209}(\bissue{1}),
		\bfpage{12}
		(\byear{2026})
		\doiurl{10.1007/s10957-026-02947-x}
	\end{barticle}
	\endbibitem
	
	\bibitem[\protect\citeauthoryear{Sato}{2027}]{Sato2026}
	\begin{barticle}
		\bauthor{\bsnm{Sato}, \binits{H.}}:
		\batitle{Second-order geometry and {R}iemannian {N}ewton-type methods for
			optimization on the indefinite {S}tiefel manifold}.
		\bjtitle{Signal Process.}
		\bvolume{252},
		\bfpage{110919}
		(\byear{2027})
		\doiurl{10.1016/j.sigpro.2026.110919}
	\end{barticle}
	\endbibitem
	
	\bibitem[\protect\citeauthoryear{Peng and Gao}{2026}]{PengGao2026}
	\begin{botherref}
		\oauthor{\bsnm{Peng}, \binits{Z.}},
		\oauthor{\bsnm{Gao}, \binits{B.}}:
		Generalized quadratic matrix manifolds: {R}iemannian geometry and computations
		(2026).
		\url{https://arxiv.org/abs/2610.28159}
	\end{botherref}
	\endbibitem
	
	\bibitem[\protect\citeauthoryear{Della-Dora}{1975}]{DDora75}
	\begin{barticle}
		\bauthor{\bsnm{Della-Dora}, \binits{J.}}:
		\batitle{Numerical linear algorithms and group theory}.
		\bjtitle{Linear Algebra Appl.}
		\bvolume{10}(\bissue{3}),
		\bfpage{267}--\blpage{283}
		(\byear{1975})
		\doiurl{10.1016/0024-3795(75)90074-9}
	\end{barticle}
	\endbibitem
	
	\bibitem[\protect\citeauthoryear{Gao et~al.}{2024}]{GSS24}
	\begin{barticle}
		\bauthor{\bsnm{Gao}, \binits{B.}},
		\bauthor{\bsnm{Son}, \binits{N.T.}},
		\bauthor{\bsnm{Stykel}, \binits{T.}}:
		\batitle{Optimization on the symplectic {S}tiefel manifold: {SR}
			decomposition-based retraction and applications}.
		\bjtitle{Linear Algebra Appl.}
		\bvolume{682},
		\bfpage{50}--\blpage{85}
		(\byear{2024})
		\doiurl{10.1016/j.laa.2023.10.025}
	\end{barticle}
	\endbibitem
	
	\bibitem[\protect\citeauthoryear{Gao et~al.}{2021a}]{GSAS21}
	\begin{barticle}
		\bauthor{\bsnm{Gao}, \binits{B.}},
		\bauthor{\bsnm{Son}, \binits{N.T.}},
		\bauthor{\bsnm{Absil}, \binits{P.-A.}},
		\bauthor{\bsnm{Stykel}, \binits{T.}}:
		\batitle{Riemannian optimization on the symplectic {S}tiefel manifold}.
		\bjtitle{SIAM J. Optim.}
		\bvolume{31}(\bissue{2}),
		\bfpage{1546}--\blpage{1575}
		(\byear{2021})
		\doiurl{10.1137/20M1348522}
	\end{barticle}
	\endbibitem
	
	\bibitem[\protect\citeauthoryear{Gao et~al.}{2021b}]{GSAS21a}
	\begin{bchapter}
		\bauthor{\bsnm{Gao}, \binits{B.}},
		\bauthor{\bsnm{Son}, \binits{N.T.}},
		\bauthor{\bsnm{Absil}, \binits{P.-A.}},
		\bauthor{\bsnm{Stykel}, \binits{T.}}:
		\bctitle{Geometry of the symplectic {S}tiefel manifold endowed with the
			{E}uclidean metric}.
		In: \beditor{\bsnm{Nielsen}, \binits{F.}},
		\beditor{\bsnm{Barbaresco}, \binits{F.}} (eds.)
		\bbtitle{Geometric Science of Information: GSI 2021}.
		\bsertitle{Lecture Notes in Computer Science},
		vol. \bseriesno{12829},
		pp. \bfpage{789}--\blpage{796}.
		\bpublisher{Springer},
		\blocation{Cham, Switzerland}
		(\byear{2021}).
		\doiurl{10.1007/978-3-030-80209-7_85}
	\end{bchapter}
	\endbibitem
	
	\bibitem[\protect\citeauthoryear{Yger et~al.}{2012}]{YgerBGR12}
	\begin{bchapter}
		\bauthor{\bsnm{Yger}, \binits{F.}},
		\bauthor{\bsnm{Berar}, \binits{M.}},
		\bauthor{\bsnm{Gasso}, \binits{G.}},
		\bauthor{\bsnm{Rakotomamonjy}, \binits{A.}}:
		\bctitle{Adaptive canonical correlation analysis based on matrix manifolds}.
		In: \beditor{\bsnm{Langford}, \binits{J.}},
		\beditor{\bsnm{Pineau}, \binits{J.}} (eds.)
		\bbtitle{Proceedings of the 29th International Conference on Machine Learning (ICML 2012)},
		pp. \bfpage{1071}--\blpage{1078}.
		\bpublisher{Omnipress},
		\blocation{New York, NY, USA}
		(\byear{2012})
	\end{bchapter}
	\endbibitem
	
	\bibitem[\protect\citeauthoryear{Sato and Aihara}{2019}]{SatoA2019}
	\begin{barticle}
		\bauthor{\bsnm{Sato}, \binits{H.}},
		\bauthor{\bsnm{Aihara}, \binits{K.}}:
		\batitle{Cholesky {QR}-based retraction on the generalized {S}tiefel manifold}.
		\bjtitle{Comput. Optim. Appl.}
		\bvolume{72},
		\bfpage{293}--\blpage{308}
		(\byear{2019})
		\doiurl{10.1007/s10589-018-0046-7}
	\end{barticle}
	\endbibitem
	
	\bibitem[\protect\citeauthoryear{Singer and Singer}{2000}]{SingerSinger2000}
	\begin{barticle}
		\bauthor{\bsnm{Singer}, \binits{S.}},
		\bauthor{\bsnm{Singer}, \binits{S.}}:
		\batitle{Rounding-error and perturbation bounds for the indefinite {QR}
			factorization}.
		\bjtitle{Linear Algebra Appl.}
		\bvolume{309}(\bissue{1-3}),
		\bfpage{103}--\blpage{119}
		(\byear{2000})
		\doiurl{10.1016/S0024-3795(99)00156-1}
	\end{barticle}
	\endbibitem
	
	\bibitem[\protect\citeauthoryear{Singer}{2006}]{Singer2006}
	\begin{barticle}
		\bauthor{\bsnm{Singer}, \binits{S.}}:
		\batitle{Indefinite {QR} factorization}.
		\bjtitle{BIT}
		\bvolume{46},
		\bfpage{141}--\blpage{161}
		(\byear{2006})
		\doiurl{10.1007/s10543-006-0044-5}
	\end{barticle}
	\endbibitem
	
	\bibitem[\protect\citeauthoryear{Rozlo\v{z}n\'{i}k et~al.}{2015}]{RozDS15}
	\begin{barticle}
		\bauthor{\bsnm{Rozlo\v{z}n\'{i}k}, \binits{M.}},
		\bauthor{\bsnm{Okulicka-D\l{}u\.{z}ewska}, \binits{F.}},
		\bauthor{\bsnm{Smoktunowicz}, \binits{A.}}:
		\batitle{Cholesky-like factorization of symmetric indefinite matrices and
			orthogonalization with respect to bilinear forms}.
		\bjtitle{SIAM J. Matrix Anal. Appl.}
		\bvolume{36}(\bissue{2}),
		\bfpage{727}--\blpage{751}
		(\byear{2015})
		\doiurl{10.1137/130947003}
	\end{barticle}
	\endbibitem
	
	\bibitem[\protect\citeauthoryear{Puntanen and Styan}{2005}]{Punta05}
	\begin{bchapter}
		\bauthor{\bsnm{Puntanen}, \binits{S.}},
		\bauthor{\bsnm{Styan}, \binits{G.P.H.}}:
		\bctitle{Historical introduction: {Issai Schur} and the early development of the
			{Schur} complement}.
		In: \beditor{\bsnm{Zhang}, \binits{F.}} (ed.)
		\bbtitle{The Schur Complement and Its Applications}.
		\bsertitle{Numerical Methods and Algorithms},
		vol. \bseriesno{4},
		pp. \bfpage{1}--\blpage{16}.
		\bpublisher{Springer},
		\blocation{Boston, MA}
		(\byear{2005}).
		\doiurl{10.1007/0-387-24273-2_1}
	\end{bchapter}
	\endbibitem
	
	\bibitem[\protect\citeauthoryear{Horn and Zhang}{2005}]{HornZ05}
	\begin{bchapter}
		\bauthor{\bsnm{Horn}, \binits{R.A.}},
		\bauthor{\bsnm{Zhang}, \binits{F.}}:
		\bctitle{Basic properties of the {Schur} complement}.
		In: \beditor{\bsnm{Zhang}, \binits{F.}} (ed.)
		\bbtitle{The Schur Complement and Its Applications}.
		\bsertitle{Numerical Methods and Algorithms},
		vol. \bseriesno{4},
		pp. \bfpage{17}--\blpage{46}.
		\bpublisher{Springer},
		\blocation{Boston, MA}
		(\byear{2005}).
		\doiurl{10.1007/0-387-24273-2_2}
	\end{bchapter}
	\endbibitem
	
	\bibitem[\protect\citeauthoryear{Zhu and Sato}{2020}]{ZhuS20}
	\begin{barticle}
		\bauthor{\bsnm{Zhu}, \binits{X.}},
		\bauthor{\bsnm{Sato}, \binits{H.}}:
		\batitle{Riemannian conjugate gradient methods with inverse retraction}.
		\bjtitle{Comput. Optim. Appl.}
		\bvolume{77},
		\bfpage{779}--\blpage{810}
		(\byear{2020})
		\doiurl{10.1007/s10589-020-00219-6}
	\end{barticle}
	\endbibitem
	
	\bibitem[\protect\citeauthoryear{Sato}{2022}]{Sato22}
	\begin{barticle}
		\bauthor{\bsnm{Sato}, \binits{H.}}:
		\batitle{Riemannian conjugate gradient methods: General framework and specific
			algorithms with convergence analyses}.
		\bjtitle{SIAM J. Optim.}
		\bvolume{32}(\bissue{4}),
		\bfpage{2690}--\blpage{2717}
		(\byear{2022})
		\doiurl{10.1137/21M1464178}
	\end{barticle}
	\endbibitem
	
	\bibitem[\protect\citeauthoryear{Ring and Wirth}{2012}]{RingW12}
	\begin{barticle}
		\bauthor{\bsnm{Ring}, \binits{W.}},
		\bauthor{\bsnm{Wirth}, \binits{B.}}:
		\batitle{Optimization methods on {R}iemannian manifolds and their application
			to shape space}.
		\bjtitle{SIAM J. Optim.}
		\bvolume{22}(\bissue{2}),
		\bfpage{596}--\blpage{627}
		(\byear{2012})
		\doiurl{10.1137/11082885X}
	\end{barticle}
	\endbibitem
	
	\bibitem[\protect\citeauthoryear{Kressner et~al.}{2014}]{KresPS2014}
	\begin{barticle}
		\bauthor{\bsnm{Kressner}, \binits{D.}},
		\bauthor{\bsnm{Pandur}, \binits{M.M.}},
		\bauthor{\bsnm{Shao}, \binits{M.}}:
		\batitle{An indefinite variant of {LOBPCG} for definite matrix pencils}.
		\bjtitle{Numer. Algorithms}
		\bvolume{66},
		\bfpage{681}--\blpage{703}
		(\byear{2014})
		\doiurl{10.1007/s11075-013-9754-3}
	\end{barticle}
	\endbibitem
	
	\bibitem[\protect\citeauthoryear{Bai and Li}{2013}]{BaiL13}
	\begin{barticle}
		\bauthor{\bsnm{Bai}, \binits{Z.}},
		\bauthor{\bsnm{Li}, \binits{R.-C.}}:
		\batitle{Minimization principles for the linear response eigenvalue problem
			{II}: Computation}.
		\bjtitle{SIAM J. Matrix Anal. Appl.}
		\bvolume{34}(\bissue{2}),
		\bfpage{392}--\blpage{416}
		(\byear{2013})
		\doiurl{10.1137/110838972}
	\end{barticle}
	\endbibitem
	
\end{thebibliography}




\end{document}